\documentclass[oneside]{amsart}

\usepackage[T1]{fontenc}
\usepackage{crimson}
\usepackage[dvipsnames]{xcolor}
\usepackage{xcolor,amssymb,enumerate,tikz-cd,amsmath,mathrsfs,mathtools,enumitem,changepage,
mathdots,eucal,xspace,amsthm,parskip,cancel,
amsfonts,fge,xpatch,array,pgfplots,mathabx,stackrel,stmaryrd,makecell,tabularx,comment,bbm}
\usepackage[table]{xcolor}
\usetikzlibrary{3d,patterns}

\usepackage{adjustbox}
\usepackage{xypic}
\usepackage{graphicx}

\newcolumntype{C}{>{\centering\arraybackslash}X}

\pgfplotsset{compat=1.18}

\usepackage{scalerel}[2016/12/29]
\usepackage{xparse,subcaption}

\usepackage{hyperref}
\usepackage{cleveref}

\newcommand{\un}{\mathbbm{1}}
\newcommand{\bA}{\A}

\newcommand{\bZ}{\mathbf{Z}}
\newcommand{\bF}{\mathbf{F}}

\newcommand{\C}{\mathbf{C}}

\newcommand{\bC}{\C}

\newcommand{\bQ}{\mathbf{Q}}
\newcommand{\bN}{\mathbf{N}}
\newcommand{\N}{\bN}
\newcommand{\bP}{\mathbf{P}}

\newcommand{\mO}{\mathcal{O}}
\newcommand{\calO}{\mO}

\newcommand{\mX}{X}
\newcommand{\Spec}{{\rm{Spec}}}
\newcommand{\cospec}{{\rm{cospec}}}
\newcommand{\Id}{{\rm{Id}}}
\newcommand{\ii}{$\infty$}
\newcommand{\ie}{i.e. }
\newcommand{\nn}{\nonumber}

\newcommand{\rat}{\mathrm{rat}}
\newcommand{\D}{\mathrm{D}}
\newcommand{\MHM}{\mathrm{MHM}}
\newcommand{\Fin}{\mathrm{Fin}}
\newcommand{\Surj}{\mathrm{Surj}}
\newcommand{\Mod}{\mathrm{Mod}}
\newcommand{\DTM}{\mathrm{DTM}}
\newcommand{\gm}{\mathrm{gm}}

\newcommand{\uni}{\mathrm{uni}}
\newcommand{\quni}{\mathrm{quni}}
\newcommand{\qxuni}{\mathrm{(q)uni}}
\newcommand{\Sp}{\mathrm{Sp}}

\newcommand{\Spuni}{\Sp^{\uni}}
\newcommand{\Spquni}{\Sp^{\quni}}
\newcommand{\Spqxuni}{\Sp^{\qxuni}}

\newcommand{\TS}{\mathrm{TS}}
\newcommand{\Piqxuni}{\Pi^{\qxuni}}
\newcommand{\Piquni}{\Pi^{\quni}}
\newcommand{\Piuni}{\Pi^{\uni}}
\newcommand{\Psiqxuni}{\Psi^{\qxuni}}
\newcommand{\Psiuni}{\Psi^{\uni}}
\newcommand{\Phiquni}{\Phi^{\quni}} 
\newcommand{\Phiqxuni}{\Phi^{\qxuni}}

\newcommand{\Psiquni}{\Psi^{\quni}}
\newcommand{\psiuni}{\psi^{\uni}}
\newcommand{\psiqxuni}{\psi^{\qxuni}}
\newcommand{\psiquni}{\psi^{\quni}}

\newcommand{\Gm}{\mathbf G_{\mathrm m}}
\newcommand{\GmX}[1]{\mathbf G_{\mathrm m, #1}}

\newcommand{\add}{\mathrm{add}}

\newcommand{\pr}{\mathrm{pr}}
\newcommand{\act}{\mathrm{act}}
\newcommand{\mult}{\mathrm{mult}}

\newcommand{\id}{\Id}
\newcommand{\A}{\mathbf A}

\newcommand{\Z}{\mathbf Z}
\newcommand{\Q}{\mathbf Q}
\renewcommand{\r}{\rightarrow} 
\newcommand{\x}{\times} 
\renewcommand{\t}{\otimes} 
\renewcommand{\L}{\mathrm {L}}
\newcommand{\Cat}{\mathrm {Cat}}
\newcommand{\PrLomegast}{\mathrm{Pr}^{\L}_{\omega, \mathrm{St}}}
\newcommand{\PrL}{\mathrm{Pr}^\L}
\newcommand{\PrLStomega}{\PrLomegast}

\def\category#1{\mathrm{#1}}

\newcommand{\Ind}{\category{Ind}}

\newcommand{\colim}{\operatorname{colim}}

\newcommand{\Hom}{\mathrm{Hom}}
\newcommand{\Cart}{\mathrm{Cart}}

\newcommand{\Hdg}{\mathrm{Hdg}}
\newcommand{\Bti}{\mathrm{Bti}}
\newcommand{\ev}{\mathrm{ev}}
\newcommand{\Fun}{\mathrm{Fun}}

\newcommand{\cofib}{\mathrm{cofib}}
\newcommand{\IHom}{\underline\Hom}
\newcommand{\TAct}{\mathrm{TAct}}
\newcommand{\opp}{\mathrm{op}}
\newcommand{\TFix}{\mathrm{TFix}}
\newcommand{\Fix}{\mathrm{Fix}}
\newcommand{\Map}{\mathrm{Map}}

\newcommand{\DM}{\mathrm{DM}}
\newcommand{\SH}{\mathrm{SH}}
\newcommand{\pt}{\mathrm{pt}}
\newcommand{\PrLSt}{\mathrm{Pr}^{\mathrm L}_{\mathrm{St}}}
\newcommand{\SHdeco}{\SH^{\ast, \boxtimes}_!}
\newcommand{\SHgm}{\SH_{\mathrm{gm}}}

\newcommand{\SHuni}{\SH^\uni} 
\newcommand{\SHquni}{\SH^\quni}
\newcommand{\SHqxuni}{\SH^\qxuni}
\newcommand{\SHTuni}{\SH^{T\text{-}\uni}}
\newcommand{\SHTquni}{\SH^{T\text{-}\quni}}
\newcommand{\SHTqxuni}{\SHXqxuni {T}}
\newcommand{\SHXqxuni}[1]{\SH^{#1\text{-}\qxuni}}

\newcommand{\SHXquni}[1]{\SH^{#1\text{-}\quni}}

\newcommand{\im}{\mathrm{im}}

\newcommand{\St}{\mathrm{St}}
\newcommand{\PSt}{\mathrm{PSt}}
\newcommand{\AlgSp}{\mathrm{AlgSp}}
\newcommand{\Corr}{\mathrm{Corr}}

\newcommand{\et}{\mathrm{et}}

\numberwithin{equation}{section}

\newtheorem{thm}{Theorem}
\newtheorem{thmX}{Theorem}

\newtheorem{corX}{Corollary}
\newtheorem{conjX}{Conjecture}
\newtheorem{assX}{Assumption}

\theoremstyle{definition}
\newtheorem{expectation}{Expectation}
\newtheorem*{expectation*}{Expectation}
\newtheorem{defn}{Definition}
\newtheorem*{defn*}{Definition}
\newtheorem{idea}{Definition}
\newtheorem*{idea*}{Definition}
\newtheorem{ass}{Assumption}
\newtheorem{ass*}{Assumption}
\newtheorem{rem}{Remark}
\newtheorem*{rem*}{Remark}
\newtheorem{example}{Example}
\newtheorem*{example*}{Example}
\newtheorem{construction}{Construction}
\newtheorem*{construction*}{Construction}
\newtheorem{varnt}{Variant}
\newtheorem*{varnt*}{Variant}
\newtheorem{notat}{Notation}
\newtheorem*{notat*}{Notation}
\newtheorem{warning}{Warning}
\newtheorem*{warning*}{Warning}
\newtheorem{ques}{Question}
\newtheorem*{ques*}{Question}
\newtheorem{attempt}{Attempt}
\newtheorem*{attempt*}{Attempt}
\newtheorem{lemdefn}{Lemma-Definition}
\newtheorem*{lemdefn*}{Lemma-Definition}

\theoremstyle{plain}
\newtheorem{prop}{Proposition}
\newtheorem*{prop*}{Proposition}
\newtheorem{theorem}{Theorem}
\newtheorem*{theorem*}{Theorem}
\newtheorem{lem}{Lemma}
\newtheorem*{lem*}{Lemma}
\newtheorem{cor}{Corollary}
\newtheorem*{cor*}{Corollary}
\crefname{cor}{Corollary}{Corollaries}
\newtheorem{conj}{Conjecture}
\newtheorem*{conj*}{Conjecture}

\makeatletter
\let\c@corX\c@thmX

\let\c@conjX\c@thmX

\let\c@assX\c@thmX

\def\cref@globalaliascounter#1{%
  \global\expandafter\let\csname c@#1\endcsname\c@equation
  \global\expandafter\def\csname the#1\endcsname{\theequation}%
}
\foreach \thmenv in {thm,expectation,defn,idea,ass,rem,example,construction,varnt,notat,warning,ques,attempt,lemdefn,prop,theorem,lem,cor,conj}{%
  \cref@globalaliascounter{\thmenv}%
}
\makeatother

\newcommand{\thmm}{\begin{thm}}\newcommand{\xthmm}{\end{thm}}
\newcommand{\thmx}{\begin{thmX}}\newcommand{\xthmx}{\end{thmX}}
\newcommand{\coro}{\begin{cor}}\newcommand{\xcoro}{\end{cor}}
\newcommand{\cors}{\begin{cor*}}\newcommand{\xcors}{\end{cor*}}
\newcommand{\corx}{\begin{corX}}\newcommand{\xcorx}{\end{corX}}
\newcommand{\prpn}{\begin{prop}}\newcommand{\xprpn}{\end{prop}}

\newcommand{\prps}{\begin{prop*}}\newcommand{\xprps}{\end{prop*}}
\newcommand{\propp}{\prpn}\newcommand{\xprop}{\xprpn}
\newcommand{\cnjj}{\begin{conj}}\newcommand{\xcnjj}{\end{conj}}
\newcommand{\cnjs}{\begin{conj*}}\newcommand{\xcnjs}{\end{conj*}}
\newcommand{\cnjx}{\begin{conjX}}\newcommand{\xcnjx}{\end{conjX}}
\newcommand{\lemm}{\begin{lem}}\newcommand{\xlemm}{\end{lem}}
\newcommand{\lems}{\begin{lem*}}\newcommand{\xlems}{\end{lem*}}
\newcommand{\theo}{\begin{theorem}}\newcommand{\xtheo}{\end{theorem}}
\newcommand{\thes}{\begin{theorem*}}\newcommand{\xthes}{\end{theorem*}}
\newcommand{\assx}{\begin{assX}}\newcommand{\xassx}{\end{assX}}
\newcommand{\defi}{\begin{defn}}\newcommand{\xdefi}{\end{defn}}
\newcommand{\defs}{\begin{defn*}}\newcommand{\xdefs}{\end{defn*}}
\newcommand{\idee}{\begin{idea}}\newcommand{\xidee}{\end{idea}}
\newcommand{\ides}{\begin{idea*}}\newcommand{\xides}{\end{idea*}}
\newcommand{\assm}{\begin{ass}}\newcommand{\xassm}{\end{ass}}
\newcommand{\asss}{\begin{ass*}}\newcommand{\xasss}{\end{ass*}}
\newcommand{\rema}{\begin{rem}}\newcommand{\xrema}{\end{rem}}
\newcommand{\rems}{\begin{rem*}}\newcommand{\xrems}{\end{rem*}}
\newcommand{\expe}{\begin{expectation}}\newcommand{\xexpe}{\end{expectation}}
\newcommand{\exps}{\begin{expectation*}}\newcommand{\xexps}{\end{expectation*}}
\newcommand{\exam}{\begin{example}}\newcommand{\xexam}{\end{example}}
\newcommand{\exas}{\begin{example*}}\newcommand{\xexas}{\end{example*}}
\newcommand{\cons}{\begin{construction}}\newcommand{\xcons}{\end{construction}}
\newcommand{\cnss}{\begin{construction*}}\newcommand{\xcnss}{\end{construction*}}
\newcommand{\varn}{\begin{varnt}}\newcommand{\xvarn}{\end{varnt}}
\newcommand{\vars}{\begin{varnt*}}\newcommand{\xvars}{\end{varnt*}}
\newcommand{\nota}{\begin{notat}}\newcommand{\xnota}{\end{notat}}
\newcommand{\nots}{\begin{notat*}}\newcommand{\xnots}{\end{notat*}}
\newcommand{\warn}{\begin{warning}}\newcommand{\xwarn}{\end{warning}}
\newcommand{\wars}{\begin{warning*}}\newcommand{\xwars}{\end{warning*}}
\newcommand{\quet}{\begin{ques}}\newcommand{\xquet}{\end{ques}}
\newcommand{\quss}{\begin{ques*}}\newcommand{\xquss}{\end{ques*}}
\newcommand{\atte}{\begin{attempt}}\newcommand{\xatte}{\end{attempt}}
\newcommand{\atts}{\begin{attempt*}}\newcommand{\xatts}{\end{attempt*}}
\newcommand{\ldef}{\begin{lemdefn}}\newcommand{\xldef}{\end{lemdefn}}
\newcommand{\ldfs}{\begin{lemdefn*}}\newcommand{\xldfs}{\end{lemdefn*}}
\newcommand{\pf}{\begin{proof}}\newcommand{\xpf}{\end{proof}}

\title{The motivic Thom--Sebastiani theorem}
\author{Pierre Descombes}
\address{Departement de Mathematique, EPFL Lausanne}
\email{pierre.descombes3@gmail.com}

\author{Jakob Scholbach}
\address{Università degli Studi di Padova}
\email{jakob.scholbach@unipd.it}

\begin{document}
\begin{abstract}
For stacks over a field of characteristic 0, we prove a  Thom--Sebastiani theorem for motivic sheaves relating quasi-unipotent nearby cycles for two potentials $f_1$, $f_2$ to the ones of $f_1 + f_2$ and $f_1 \cdot f_2$. The additive case is both a motivic lift of Deligne's, Illusie's and Saito's Thom--Sebastiani isomorphism for $\ell$-adic sheaves and mixed Hodge modules, and a categorification of Denef--Loeser's Thom--Sebastiani formula in the Grothendieck ring of varieties.
\end{abstract}
\maketitle

\tableofcontents

\section{Introduction}

In many branches of geometry, given a manifold, scheme or stack $X$ equipped with a potential, i.e., a function $f$ from $X$ to a line, nearby cycles are a potent tool to relate the cohomology of the (often singular) fiber $f^{-1}(0)$ to the cohomology of the fibers $f^{-1}(x)$, with $x$ close to 0.
The \emph{Thom--Sebastiani theorem}, originating from complex geometry in \cite{sebastiani1971resultat}, relates the nearby and vanishing cycles for two functions $f_1$ and $f_2$ to the ones of $f_1 + f_2$. Related results hold in the context of étale sheaves, and also for mixed Hodge modules \cite{illusie2017around, saito2026thom}.
The goal of this paper is to refine and unify these results by a motivic statement, and to provide a similar statement concerning nearby cycles for the product $f_1 \cdot f_2$.

\subsection{Quasi-unipotent motives}
We introduce a notion of unipotent and quasi-unipotent objects in $\SH(X)$, the stable $\A^1$-homotopy category due to Morel--Voevodsky and Ayoub, for any scheme or stack $X$ with the action of a split torus $T$ over some base scheme $S$.
The full subcategory $\SHquni(X) \subset \SH(X)$ is defined to be the full stable presentable subcategory generated by the images of the pullback functors
along the quotient maps 
$$X \to X /_n T := X / x \sim t^n \cdot x$$
of the $n$-power $T$-action, for all $n \ge 1$ that are invertible on $S$.
The unipotent version $\SH^{\uni}(X)$ is defined similarly, except that we only allow $n=1$.
In \Cref{prop-functoriality SH quni}, we show this affords the structure of a six-functor formalism (where !-able morphisms $(X, T) \r (X', T')$ are required to be isomorphisms on the torus component).
For example, the additive and multiplicative convolutions, i.e., *-pushforward along $\add, \mult : \A^1 \x \A^1 \r \A^1$, preserve the subcategory $\SHqxuni(\A^1) \subset \SH(\A^1)$ (\Cref{prop-SHquni ring structure}).
A key fact is \Cref{lem2TorusAct}, where we prove that for an action of $T \x T'$ on $X$, we have
$$\SHXqxuni{T}(X) \cap \SHXqxuni{T'}(X) = \SHXqxuni{T \x T'}(X).$$

In the unipotent case, $\SH^{\uni}(T)$ is essentially the $\SH$-analogue of the category of Tate motives $\DTM(T)$.
For the étale version of the stable homotopy category, there is an equivalence
$$\SH_\et(X) \t_{\SH_\et(S)} \SHquni_\et(T) \stackrel \simeq \r \SHquni_\et(X \x T)$$
(\Cref{Lem-Kun}). In the Nisnevich case no such simplification is possible: 
$$\SH(X) \t_{\SH(S)} \SHquni(T) \subset \SHquni(X \x T)$$
from \eqref{KunnethQuni} is a proper inclusion (\Cref{lemm-Kunneth not essentially surjective}) and we use the right-hand category throughout.

\subsection{Quasi-unipotent nearby cycles}
We discuss the (quasi-)unipotent nearby cycles functor, originally due to Ayoub \cite[Sections~3.4, 3.5]{Ayoub2018LesSOII}, following the blueprint of \cite[Section~3]{Cass2024CentralMO}.
One small but conceptually important tweak is that we consider (quasi-)unipotent sheaves on $X \x \A^1$ (with $\Gm$ acting on $\A^1$), rather than on $X \x \Gm$.
For fixed $f : X \r \A^1$, we define the \emph{(quasi-)unipotent specialization functor} $\Spqxuni_f$ in \Cref{defi-specialization} as the composite
$$\Spqxuni_f : \SH(X) \stackrel{\Gamma_{f?}} \r \SHqxuni(X \x \A^1) \stackrel{(i \x \id)^*} \r \SHqxuni(X_s \x \A^1),$$
where $\Gamma_f : X \r X \x \A^1$ is the graph of $f$ and $i : X_s := f^{-1}(0) \r X$.
Here the first functor $\Gamma_{f ?}$ is the right adjoint of the pullback functor $\SHqxuni(X \x \A^1) \stackrel{\Gamma_f^*} \r \SHqxuni(X) = \SH(X)$.
I.e., it is the usual pushforward $\Gamma_{f*}$ followed by the process of forcing the object to become (quasi-)unipotent. This admits a variant given by
$$\Psiqxuni_f : \SH(X_\eta) \stackrel{\Gamma_{f_\eta?}} \r \SHqxuni(X_\eta \x \Gm) \stackrel{(i \x \id)^* (j \x \id)_*} \r \SHqxuni(X_s \x \Gm),$$
the \emph{(quasi-)unipotent nearby cycles functor} (\Cref{defi-monodromic nearby cycles}), where $j : X_\eta := f^{-1}(\Gm) \r X$.
In fact, the (co)stalk at $0 \in \A^1$ of $\Spqxuni_f$ is just the usual functor $i^*$ resp. $i^!$ (\eqref{eqn-p_* Sp = 0^* Sp = i^*}, \eqref{eqn-i^! = 0^! Sp = p_! Sp}), so that $\Psiqxuni_f \simeq u^* \Spqxuni_f j_*$ for $u : X_s \x \Gm \r X_s \x \A^1$ (\Cref{coro-Spqxuni open}). Therefore, the specialization and nearby cycles functors carry similar content, but $\Spqxuni_f$ is more canonical from the point of view of Thom--Sebastiani.

Similarly to a result of Ivorra--Sebag \cite[Theorem~1.2]{ivorra2023nearby}, a key fact is the computation of $\Spqxuni_f$ in the presence of an action of the multiplicative monoid $\A^1$ on $X$ (compatible under $f$ with the standard action $\lambda \cdot t := \lambda^d t$, $d \ge 1$).
In this case the restriction of $\Spqxuni_f$ to the fixed points $\Fix(X) \subset X$ admits an explicit simple formula (\Cref{prop-compute Sp in contracting situation}).

Extending \cite[Proposition~3.22]{Cass2024CentralMO} to the quasi-unipotent case, we also prove a comparison of the functor $\psiquni_f := 1^* \Psiquni_f$ with Ayoub's tame nearby cycles functor \cite[Section~3.5]{Ayoub2018LesSOII}, using its description in \cite[Proposition~1.5.7]{preis2023motivic} (\Cref{coro-comparison Ayoub}).
We also show that $\Spqxuni_f$ agrees with Verdier's specialization functor \cite{Verdiespecial}, which is defined using the deformation to the normal cone $D_f := X[R, T] / (RT - f)$: there is an isomorphism
$$\Spqxuni_f \simeq \psiqxuni_T q^*,$$
where $\psiqxuni_T := 1^* \Psiqxuni_T$ is the nearby cycles functor for $T : D_f \r \A^1$ and $q : X \x \Gm \r X$ (\Cref{PropVerdSp}).
We introduce the \emph{(quasi-)unipotent vanishing cycles} $\phi^{\qxuni}_f$ and prove that they are given by
$$\phi^{\qxuni}_f \simeq 1^* P_{\exp} \Spqxuni_f,$$
where $P_{\exp}$ is the projection onto the category of exponential motives \cite{FresanJossen:ExponentialMotives, Gallauer2022ExponentiationOC, CassHoveScholbach:Exponential} (\Cref{lemm-P exp Phi}).

\subsection{Thom--Sebastiani}

Let $f_r : X_r \r \A^1$ ($r = 1, 2$) be two functions on two stacks, with zero loci $Z_r := f_r^{-1}(0)$.
We consider their sum and product
$$f_1 + f_2, \ f_1 \cdot f_2 : X := X_1 \x X_2 \r \A^1,$$
and write $i_\add$ and $i_\mult$ for the inclusions of $Z := Z_1 \x Z_2$ into the zero loci of $f_1 + f_2$ and $f_1 \cdot f_2$, respectively.
The \emph{additive} and \emph{multiplicative convolution} of $F_r \in \SH(Z_r \x \A^1)$ are the objects of $\SH(Z \x \A^1)$ given by
$$F_1 \boxplus F_2 := (\id_Z \x \add)_* (F_1 \boxtimes F_2), \ \ F_1 \boxdot F_2 := (\id_Z \x \mult)_* (F_1 \boxtimes F_2).$$
As was mentioned above, both operations preserve (quasi-)unipotent objects (\Cref{prop-SHquni ring structure}).

\begin{thmX}[Motivic Thom--Sebastiani, \Cref{theo-TS}]
Suppose that $S = \Spec k$, a field of characteristic 0.
For $M_r \in \SH(X_r)$, there are functorial isomorphisms:
\begin{eqnarray*}
\Spquni_{f_1} M_1 \boxplus \Spquni_{f_2} M_2 & \stackrel \simeq \r & i_\add^* \Spquni_{f_1 + f_2} (M_1 \boxtimes M_2), \\
\Spquni_{f_1} M_1 \boxdot \Spquni_{f_2} M_2 & \stackrel \simeq \r & i_\mult^* \Spquni_{f_1 \cdot f_2} (M_1 \boxtimes M_2).
\end{eqnarray*}
\end{thmX}

The proof of this theorem uses Ayoub's result on conservativity for specialization systems (\Cref{propAyoubRed}), which allows us to reduce to the case where $f_1$ and $f_2$ are maps of the form $\A^1 \r \A^1$, $t \mapsto t^n$, or $\A^1 \x \Gm \r \A^1$, $(t, u) \mapsto u t^n$, for $n \ge 1$, in which case the above computation for a contracting $\A^1$-action gives the result.

\begin{corX}[Multiplicative Thom--Sebastiani for nearby cycles, additive version for vanishing cycles, \Cref{coro-TS Psi,coro-vanishing TS add}]
In the situation of the theorem, there are isomorphisms 
\begin{eqnarray*}
\Psiquni_{f_1} - \boxdot \Psiquni_{f_2} - & \simeq & i_\mult^* \Psiquni_{f_1 \cdot f_2} (- \boxtimes -), \\
\Phiquni_{f_1} - \boxplus \Phiquni_{f_2} - & \simeq & i_\add^* \Phiquni_{f_1 + f_2}(- \boxtimes -).
\end{eqnarray*}
\end{corX}

\subsection{Relation to earlier works}
We work with $\SH$ throughout for clarity of exposition, but our method applies to any homotopy invariant six-functor formalism such as modules over motivic ring spectra including Nori motives, mixed Hodge modules, or étale sheaves (away from the characteristics of $S$).
In this section we relate our results to precursors in the literature.
In the topological setting, as proven in \cite{sebastiani1971resultat}, and expressed in a functorial way in \cite{massey2001sebastiani}, for two holomorphic functions $f_r:X_r\to\bC$ ($r=1,2$), one has a natural isomorphism of functors:
\begin{align}
    \phi_{f_1}\boxtimes\phi_{f_2}\simeq (i_\add)^\ast \phi_{f_1+f_2}: \D^b(X_1,\bC)\times \D^b(X_2,\bC)\to \D^b(Z_1\times Z_2,\bC),
\end{align}
where $\phi$ is the functor of vanishing cycles without the monodromy. This isomorphism is compatible with the monodromy. In particular, in the case of two functions with isolated singularities studied in \cite{sebastiani1971resultat}, their sum has isolated singularities, and the vanishing cycles of the sum are the product of the vanishing cycles, with the monodromy being the product of the monodromies.\medskip

It was remarked by Deligne in \cite{Deligneconf} that this theorem cannot hold in the algebraic setting, for $\ell$-adic sheaves, because of the weight refinement. The problem arises in the computation of vanishing cycles of quadratic functions in \cite[Exposé XV]{SGAVII}: the vanishing cycles of $x^2+y^2:\bA^2\to\bA^1$ have weight $2$, which would suggest that the vanishing cycles of $x^2$ would be a one-dimensional Galois representation of weight $1$, which is impossible! Deligne noted that a crucial step in the proof of Thom--Sebastiani \cite{sebastiani1971resultat} was the use of the join construction, namely the contractibility of the segment $(1,0)-(0,1)$, which does not exist algebraically. He suggested avoiding this by considering the convolution product. 
Namely, for $f : X \r \A^1$ with $Z :=f^{-1}(0)$, one has to consider the monodromic vanishing cycles
$\Phi_f : \D^b(X,\bQ_\ell) \to \D^b(Z \times \A^1,\bQ_\ell)$, extended by $0$ from $Z \times \Gm$, where $\Gm$ encodes the monodromy.
Then, considering the sum $\add:\A^1\x\A^1\to\A^1$, Deligne claimed that the algebraic version of Thom--Sebastiani must be expressed using the convolution product $\boxplus:=\add_\ast(-\boxtimes-)$:
\begin{align}
    \Phi_{f_1}\boxplus\Phi_{f_2}\simeq (i_\add\times \Id)^\ast \Phi_{f_1+f_2}: \D^b(X_1,\bQ_\ell)\times \D^b(X_2,\bQ_\ell)\to \D^b(Z_1\times Z_2\times\A^1,\bQ_\ell).
\end{align}

Illusie gave a proof of Thom--Sebastiani as claimed by Deligne for $\ell$-adic sheaves in \cite{illusie2017around}. His construction uses the $\ell$-adic definition of the vanishing cycles using Henselization, which cannot be used with $\Q$- or $\Z$-coefficients, hence not in the motivic world, as was remarked by Ayoub. In the motivic world, one must use Ayoub's definition of nearby (and then vanishing) cycles from \cite[Section 3.5]{Ayoub2018LesSOII}, using a simplicial replacement of the (non-existent) universal cover of $\Gm$. A natural replacement of Henselization in this setting is provided by Verdier's specialization functor from \cite{Verdiespecial}, which was used by Saito in \cite{saito2026thom}. Saito has used the description of Verdier's specialization using the deformation to the normal cone, and used the functoriality of the deformation to the normal cone to build the Thom--Sebastiani morphism. As said above, we have preferred to introduce a new description of Verdier's specialization, in the spirit of the description of unipotent nearby cycles given in \cite[Section 3]{Cass2024CentralMO}, in which compatibility with sums and products of functions becomes more evident, but our construction coincides a posteriori with Saito's construction, see Section \ref{Sect-Saitodef}.\medskip

In \cite{denef1999motivic}, Denef and Loeser have proven a Thom--Sebastiani theorem in the Grothendieck ring of varieties (their theory works for schemes over an agebraically closed field $k$ of characteristic $0$). They have defined for a $k$-scheme $X$ a monodromic version of the Grothendieck ring of varieties denoted $K^{\hat{\mu}}_0(\mathrm{Var}_X)$, endowed with a convolution product $\boxplus$. For $f:X\to\A^1$ with $X$ a smooth $k$-scheme, they have defined an element $[\Psi_f]\in K^{\hat{\mu}}_0(\mathrm{Var}_{X_s}) $, the motivic monodromic nearby cycle, and have defined the motivic monodromic vanishing cycle to be $[\Phi_f]:=[\Psi_f]-[X_s]\in K^{\hat{\mu}}_0(\mathrm{Var}_{X_s})$. They have proven that, given two functions $f_r$ ($r=1,2$), the vanishing cycles satisfy the following equality in $K^{\hat{\mu}}_0(\mathrm{Var}_Z)$
$$[\Phi_{f_1}]\boxplus [\Phi_{f_2}]=(i_\add)^\ast  [\Phi_{f_1+f_2}].$$

In \cite{IvorraSebag:Quasi-Unipotent}, generalizing \cite{Ayoub2017MotivesOR}, the authors have introduced, for $X$ a quasi-projective scheme over an algebraically closed field of characteristic $0$, a subcategory of $\SH(X\x\Gm)$ denoted $\mathrm{QUSH}(X)$. It is the stable cocomplete category generated by the relative motives of some schemes over $X\x\Gm$ which are equivariant with respect to the action of $\Gm$ on $X\x\Gm$ acting on the second factor with some power $n$. In particular, we have $\mathrm{QUSH}(X)\subset \SHquni(X\x\Gm)$ (our definition was inspired by the one of $\mathrm{QUSH}$). In \cite[Proposition 5.2.1]{IvorraSebag:Quasi-Unipotent}, the authors provide a realization map:
$$\chi^{\hat{\mu}}_{X,\gm}:K^{\hat{\mu}}_0(\mathrm{Var}_{X_s})\to K_0(\mathrm{QUSH}(X_s))(\to K_0( \SHquni_{\gm}(X_s\x\Gm)))$$
compatible with the convolution product $\boxplus$. Under this realization map \cite{IvorraSebag:Quasi-Unipotent} (along with Proposition \ref{propVerdMon}) gives an equality:
$$\chi^{\hat{\mu}}_{X,\gm}([\Psi_f])=[\Psi_f\un_X]\in K_0( \SHquni_{\gm}(X_s\x\Gm))$$
which also directly gives, using the cofiber sequence $p^\ast i^\ast\to \Psi_f\to \Phi_f$:
$$\chi^{\hat{\mu}}_{X,\gm}([\Phi_f])=[\Phi_f\un_X]\in K_0( \SHquni_{\gm}(X_s\x\Gm)).$$
Under these equalities, our Thom--Sebastiani isomorphism can then be seen as a categorification of the Denef--Loeser formula from \cite{denef1999motivic}. The approach in op.~cit., using Fourier transform and exponential integrals, is very different from ours.

\subsection{Acknowledgements}

P.D.~wants to thank Swann Tubach for many explanations about six functors and motivic sheaves, and a discussion at an earlier stage of the project that helped him understand the coherent version of Thom--Sebastiani presented in Section \ref{Sect-coh-Thomseb}, and also Dominic Joyce, for discussions on Saito's work at an earlier stage of the project.
J.S.~acknowledges funding by the European Union (Project Number: 101168795-REMOLD, Call: HORIZON-MSCA-2023-DN-01).

\section{Recollections and preliminaries}

Throughout this paper, let $S$ be an affine base scheme.
Moreover, $k$ is a field of exponential characteristic $p$.

\subsection{The stable $\A^1$-homotopy category on stacks}

We consider here the lisse-extension of $\SH$ to stacks, following \cite{chowdhury2024non} and \cite{khan2025lisse}. We denote by $\St$ and $\AlgSp$ the category of Artin stacks locally of finite presentation over $S$, and its full subcategory of algebraic spaces of finite presentation. For a group scheme $G$ acting on a scheme $X$, we write $X/G \in \St$ for the stack quotient. In particular, we write $BG := \pt / G := S / G$ for the stack quotient.\medskip

Below, we call a collection of maps $f_i : Y_i \r X$, with $Y_i \in \AlgSp$ and $X \in \St$, a \emph{lisse-Nisnevich cover} if the $f_i$ are smooth and admit (not necessarily representable) sections Nisnevich-locally on $X$, see \cite[Definition 2.1]{chowdhury2024non}. By \cite[Proposition~5.1]{chowdhury2024non}, every object in $\St$ admits a smooth cover with Nisnevich-local sections from a scheme.

\exam
When $G$ is a special group scheme (e.g., $\Gm$, $\mathrm{GL}_r$), any $G$-torsor is Zariski (hence also Nisnevich) locally trivial. Then, for any algebraic space $X$ with an action of $G$, $X\to X/G$ is a lisse-Nisnevich cover (see \cite[Theorem 9.5]{khan2022equivariant}). When $G$ is not special, this is no longer true: however, it suffices to embed $G$ in some $\mathrm{GL}_r$, and then $X\x^G \mathrm{GL}_r\to X\x^G \mathrm{GL}_r/\mathrm{GL}_r=X/G$ is a lisse-Nisnevich cover. For example, for $T$ a split torus, $X\to X/T$ is a lisse-Nisnevich cover, but $S\to B\mu_n$ is not a lisse-Nisnevich cover: instead, one writes $B\mu_n=\Gm/_n\Gm$, the quotient by the power $n$ action of $\Gm$ on itself, and the map $\Gm\to B\mu_n$ is a lisse-Nisnevich cover.
\xexam

We consider the symmetric monoidal \ii-category $\Corr(\St)$ of spans, whose objects are those of $\St$, and whose $1$-morphisms are arbitrary spans $X\overset{f}{\leftarrow}Z\overset{g}{\to}Y$. We consider the lax symmetric monoidal functor
\begin{align}
\SH := \SHdeco:\Corr(\St)\to \PrLSt \label{eqn-SH^*_!}
\end{align}
obtained by lisse extension in \cite[Example 7.2.2 c)]{khan2025lisse} from the formalism of the stable $\A^1$-homotopy category $\SH$ on $\AlgSp$ from \cite{khan2021voevodsky}. 
Informally, $\SH$ sends a stack $X$ to $\SH(X)$ and a span as above to $g_!f^\ast:\SH(X)\to \SH(Y)$.
The lax symmetric monoidal structure encodes the exterior product $\boxtimes:\SH(X)\x\SH(Y)\to\SH(X\x Y)$ and the unit $\un_S\in\SH(S)$.
By definition, $\SH$ has descent along smooth morphisms with Nisnevich-local sections.

\defi
For a stack $X$, we let
$$\SHgm(X) := \lim_{Y \r X} \SH(Y)^\omega,$$
where the limit runs over all smooth maps $Y \r X$ with $Y \in \AlgSp$ and is formed using *-pullback functors.
We refer to objects in this full subcategory of $\SH(X)$ as \emph{geometric objects}.
\xdefi

For $Y \in \AlgSp$, the category $\SH(Y)$ is compactly generated by objects of the form $f_\sharp \un_V(m)$, $f : V \r Y$ smooth \cite[Remark~2.55]{khan2021voevodsky}.
Compact objects are preserved under arbitrary *-pullback and !-pushforward as well as $\boxtimes$ \cite[Theorem~2.61]{khan2021voevodsky}. In particular, this implies $\SHgm(Y) = \SH(Y)^\omega$.
For stacks, these subcategories are distinct: $\un_{B\Gm} \in \SHgm(B\Gm)$, but it is not compact.

\lemm\label{LemGeomComp}
\begin{enumerate}
\item \label{item-SHgm} $(\SHgm)^{*,\boxtimes}_! : \Corr(\St, \mathrm{rfp}) \r \Cat^\mathrm{perf}$ is a lax symmetric monoidal subfunctor of $\SH$, i.e. the subcategory $\SHgm \subset \SH$ is stable under $\boxtimes$, $f^\ast$ for any $f$, and $f_!$ for $f$ representable and finitely presented.
\item \label{item-SHomega} For $X \in \St$, $\SH(X)$ is compactly generated by objects of the form $f_\sharp\un_Y(m)$ with $f:Y\to X$ smooth and $Y \in \AlgSp$. The subcategory of compact objects is stable under $\boxtimes$, $f^\ast$ for $f$ representable of finite presentation, and $f_!$ for any $f$.
\end{enumerate}
\xlemm

\pf
\eqref{item-SHgm}:
When $f$ is a map in $\AlgSp$, the preservation of $\SHgm$ under $f_!$ is \cite[Theorem~2.61]{khan2021voevodsky}, hence the result for $f$ representable of finite presentation follows by base change along a lisse-Nisnevich cover. The other two permanence properties are clear.

\eqref{item-SHomega}: 
Let $g_i : Y_i \r X$ be a lisse-Nisnevich cover by $Y_i \in \AlgSp$.
The $g_i^\ast$ are jointly conservative and continuous, so $\SH(X)$ is compactly generated by $g_{i\sharp} \SH(Y_i)^\omega$.
This confirms the claim on compact generators as well.
They are clearly preserved under $\boxtimes$ and $f^*$ (for $f$ representable and of finite presentation).
The preservation under $f_!$ follows from relative purity, which gives an isomorphism between $g_{i\sharp}$ and $g_{i!}$, up to an invertible twist by a Thom space \cite[Theorem~2]{chowdhury2024non}.\xpf

\subsection{Specialization systems}

\begin{defn}\label{defSpec} (compare~\cite[Section 3.1]{Ayoub2018LesSOII})
    For a diagram of stacks $\eta\overset{j}{\to} B\overset{i}{\leftarrow} s$ and (lax symmetric monoidal) functors
    $$    H_1 :\Corr(\St_\eta)\to \PrLSt, \ H_2 :\Corr(\St_s)\to \PrLSt$$
    the category of ((lax) symmetric monoidal) specialization systems (from $H_1$ to $H_2$, over $\eta\overset{j}{\to} B\overset{i}{\leftarrow} s$) is the category of ((lax) symmetric monoidal) lax natural transformations $H_1 \circ \eta^* \r H_2 \circ s^*$
    \[\begin{tikzcd}[row sep=small]
        & \Corr(\St_\eta)\arrow[dr,"H_1"]\arrow[dd,Rightarrow,"\Upsilon"] & \\
\Corr(\St_B)\arrow[ur,"\eta^* = -\x_B\eta"]\arrow[dr,swap,"s^* = -\x_B s"] & & \PrLSt\\
         & \Corr(\St_s)\arrow[ur,swap,"H_2"] & 
    \end{tikzcd}\]
    whose restriction to the wide subcategory of spans $(g, h)$ with $g$ smooth and $h$ proper and representable is non-lax.
\end{defn}

\rema
A lax symmetric monoidal specialization system gives for any map $f:X\to B$ a colimit-preserving functor
$$
\Upsilon_f:H_1(X_\eta)\to H_2(X_s)
$$
and, for any map $g:X'\to X$, natural transformations:
\begin{align}
    (g_s)^\ast\Upsilon_f \to \Upsilon_{f\circ g}(g_\eta)^\ast, \ 
    (g_s)_!\Upsilon_{f \circ g}  \to \Upsilon_f(g_\eta)_!\nn
\end{align}
where the former (resp. the latter) is an isomorphism when $g$ is smooth (resp. proper).
These maps are compatible with composition and base change in a coherent way. In the lax monoidal case, one furthermore gets, for $f:X\to B$, $f':X'\to B$, functorial morphisms:
\begin{align}
    \Upsilon_f\boxtimes_s\Upsilon_{f'}\to \Upsilon_{f\x_B f'}(-\boxtimes_\eta-), \ \un_s \r \Upsilon_{\id_B}(\un_\eta)
\end{align}
We say that the specialization system $\Upsilon$ is (non-lax) \emph{symmetric monoidal} if these maps are isomorphisms.
\xrema

Any $f:B'\to B$ induces a symmetric monoidal natural transformation from the functor:
$$\St_B\overset{-\times_B B'}{\to}\St_{B'}\to \St_B$$
to the identity, given on objects $X\to B$ by the projection map $\tilde{f}:X':=X\times_B B'\to X$ (over $B$). 
This induces a symmetric monoidal natural transformation:
\[\begin{tikzcd}
    \Corr(\St_B)\arrow[rr,equal]\arrow[dr,swap,"-\times_B B'"] & \cdot\arrow[d,Rightarrow,"f^\ast"] & \Corr(\St_B)\\
    & \Corr(\St_{B'})\arrow[ur] &
\end{tikzcd}\]

Hence, any six-functor formalism $H:\Corr(\St)\to \PrLSt$ gives rise to a symmetric monoidal specialization system $f^\ast$ over $B=B\overset{f}{\leftarrow}B'$. When $f$ (hence also all its base changes) is representable of finite presentation, by Lemma \ref{LemGeomComp}, it is given by pointwise left adjoints in $\PrLSt$, hence, by \Cref{LemAdj}, one gets by passing to adjoints a lax symmetric monoidal lax natural transformation $f_\ast$, which is a lax symmetric monoidal specialization system by smooth and proper base change.

\lemm
\label{LemAdj}
Given a symmetric monoidal \ii-category $C$ and two lax symmetric monoidal functors $F,G:C\to \Cat_\infty$, passing to right adjoints gives an equivalence between oplax symmetric monoidal oplax natural transformations $\alpha:F\implies G$ which are pointwise left adjoints, and lax symmetric monoidal lax natural transformations $\beta:G\implies F$ which are pointwise right adjoints.

For lax symmetric monoidal $F, G: C \to \PrL$ (or $\PrLSt$), this restricts to an equivalence between transformations (of functors to $\PrL$) where $\beta_c : G(c) \r F(c)$ preserves colimits for each $c \in C$.
\xlemm

\pf 
The first statement is the content of \cite[Corollary~3.4.8]{haugseng2023lax} applied to the operad $C^\t$, together with the identification of lax symmetric monoidal functors $C \r \Cat_\infty$ as lax transformations of $C^\t$-monoids that are strict at inert maps (see Theorem~5.3.1 and Proposition~2.4.9 there).
The final statement follows from the definition of $\Pr^{\L, \t}$, using that the evaluation $\beta_{(c_1, \dots, c_n)}$ in $C^\t$ is $\prod_i \beta_{c_i}$.
\xpf

Our proof of the Thom--Sebastiani theorem rests on the following powerful conservativity result for specialization systems due to Ayoub. Ayoub stated it for quasi-projective schemes: the result for stacks follows by using conservativity and commutation of specialization systems with pullbacks along a lisse-Nisnevich cover.

\begin{prop} \cite[Theorem~3.3.46]{Ayoub2018LesSOII}\label{propAyoubRed}
Let $k$ be a field of characteristic $0$. Consider a morphism of specialization systems
    \begin{align}
        \Upsilon\to\Upsilon':\SH\to H_2 \nonumber
    \end{align}
    over $\GmX k\overset{j}{\to} \A^1_k\overset{i=0}{\leftarrow} \pt := \Spec k$. Then it is an isomorphism if and only if $(\Upsilon_{e_n}\to \Upsilon'_{e_n})(\un_{\GmX k})$ and $(\Upsilon_{e^1_n}\to \Upsilon'_{e^1_n})(\un_{\GmX k^2})$ are isomorphisms for all $n \ge 1$,
    where
    \begin{align}
    e_n:& \ \A^1_k\to\A^1_k, \  t \mapsto t^n, \nn \\ e_n^m: & \ \A^1_k\x_k \GmX k\to\A^1_k, \ (t,u)\mapsto u^mt^n. \nonumber
\end{align}

\end{prop}

\coro
\label{coro-reduction over A1}
Let $\Upsilon \r \Upsilon'$ be a morphism of specialization systems $\SH \r H_2$ over $\A^1_k \overset{\id}{\to} \A^1_k \overset {0} {\leftarrow} \pt$.
Suppose
\begin{enumerate}
\item \label{item-ass 1} for $0 : \pt \r \A^1$, the map $\Upsilon_0 \un \r \Upsilon'_0 \un$ is an isomorphism;
\item for every $n \ge 1$, the maps $(\Upsilon_{e_n} \r \Upsilon'_{e_n}) \un_{\A^1}$ and $(\Upsilon_{e_n^1} \r \Upsilon'_{e_n^1}) \un_{\A^1 \x \Gm}$ are isomorphisms.
\end{enumerate}
Then $\Upsilon \r \Upsilon'$ is an isomorphism.
\xcoro

\pf
We first show that \eqref{item-ass 1} implies $\Upsilon_f i_* \simeq \Upsilon'_f i_*$ for any $f: X \r \A^1$ with special fiber $i: X_s \r X$.
Indeed, by resolution of singularities (cf.~\cite[Proposition~2.2.27]{Ayoub2018LesSOI}) it suffices for this to show that $\Upsilon_f i_* g_* \un \simeq \Upsilon'_f i_* g_* \un$, for $Y \r X_s$ ($X_s$ is the special fiber of $X$) proper and $Y / k$ smooth.
By compatibility with smooth pullback, the latter statement holds under \eqref{item-ass 1}.

By localization, it therefore suffices to show that $\Upsilon j_! \r \Upsilon' j_!$ is an isomorphism. This is a morphism of specialization systems over $\Gm \r \A^1 \gets 0$.
By \Cref{propAyoubRed} it suffices that $(\Upsilon_{e_n} j_! \r \Upsilon'_{e_n} j_!) \un_{\Gm}$ and $(\Upsilon_{e_n^1} j_! \r \Upsilon'_{e_n^1} j_!) \un_{\Gm \x \Gm}$ are isomorphisms. Using the localization sequence $j_! \un \r \un \r i_* \un$ once more, this follows from the above.
\xpf

\section{Quasi-unipotent motives}

In this section we develop the notion of quasi-unipotent objects in $\SH$. As usual, by a \emph{split torus} we mean an $S$-group scheme that is isomorphic to some $(\GmX S)^n$.

\subsection{Definition and basic functoriality}
\label{sect-defn basic}

\begin{defn}\label{defquni}
  Consider a stack $\mX$ with an action of a split torus $T / S$.
  We define $\SHTquni(\mX)$ to be the presentable (automatically stable) subcategory of $\SH(X)$ generated by the image of the $\ast$- (or, equivalently, $!$-) pullback along the quotient $q_n : \mX\to \mX/_nT$ by the $n$-th power action, for any $n\in\bN \cap \calO(S)^\x$.

  We define $\SHTuni(\mX)$ similarly, except that we only allow $n = 1$. 
We write $\SHqxuni$ to refer to either $\SHuni$ or $\SHquni$. We refer to objects in these subcategories as \emph{(quasi-)unipotent objects}.
\xdefi

\rema
We will drop $T$ from the notation when it is clear from the context. In particular, unless otherwise specified, $\SHqxuni(X\x T)$ is always considered using the standard $T$-action on itself.
The category $\SHqxuni(X \x T)$ can be thought of as a category of \emph{relative Artin--Tate motives}.
The word ``relative'' emphasizes that we allow, in particular, motives on $X \x T$ that are locally constant in the $T$-direction (i.e., pulled back from $X$), but whose fiber at, say, $1 \in T$, is arbitrary. Our definition is inspired by \cite[§3.2]{IvorraSebag:Quasi-Unipotent} when $X$ is a scheme and $T=\Gm$.
\xrema

\lemm
\label{lemm-SHqxuni compactly generated} The category $\SHTqxuni(X)$ is \emph{compactly} generated by $q_n^* F$, $F \in \SH(X/_n T)^\omega$, $n \in \N \cap \calO(S)^\x$.
Moreover, the inclusion
\begin{equation}
\SHTqxuni(X) \subset \SH(X)
\label{eqn-SHAT subset SH}
\end{equation}
preserves compact objects.
\xlemm

\pf
Indeed, by Lemma \ref{LemGeomComp}, $\SH(X/_n T)$ is compactly generated and, as $q_n$ is representable of finite presentation, $(q_n)^\ast$ preserves compact objects.
\xpf

\defi
\label{defi-torus actions}
Let $\TAct$ be the category of (split) \emph{torus actions}, i.e., objects are $(X, T)$ where $X \in \St$ is a stack equipped with the action of a split torus $T / S$.
Morphisms $$\Hom_\TAct((X, T), (X', T'))$$
are pairs $(f,\gamma)$ consisting of group homomorphisms $\gamma : T \r T'$ and $T$-equivariant maps $f : X \r X'$.
This category is symmetric monoidal by means of the cartesian product.
We denote by $\TFix \subset \TAct$ the wide subcategory consisting of morphisms as above where $\gamma$ is an isomorphism.
\xdefi

We consider the category $\Corr(\TAct, \TFix)$ whose morphisms are correspondences whose right legs are in $\TFix$, i.e., where $\gamma_2$ is an isomorphism:
\begin{equation}
\xymatrix{
    & (Z, T_Z) \ar[dl]_{(f_1, \gamma_1)} \ar[dr]^{(f_2, \gamma_2)} \\ 
(X_1, T_1) & & (X_2, T_2).
}
\label{eqn-span TAct}
\end{equation}

The following statement is the organizational backbone for dealing with (quasi-)unipotent motives.
Recall from \eqref{eqn-SH^*_!} the lax symmetric monoidal functor $\SH^*_!: \Corr(\St) \r \PrLSt$.
 
\propp
\label{prop-functoriality SH quni}
There is a lax symmetric monoidal functor 
\begin{eqnarray}
\SHqxuni := \SH^{\qxuni,*,\boxtimes}_! : & \Corr(\TAct, \TFix) \r \PrLSt \label{eqn-SHquni Corr} 
\end{eqnarray}
On the level of objects, it is given by $(X, T) \mapsto \SHTqxuni(X)$.
On the level of morphisms, a correspondence as in \eqref{eqn-span TAct} is mapped to:
$$\SHXqxuni{T_1}(X_1)\subset\SHXqxuni{T_Z}(X_1)\stackrel{f_1^*}\to\SHXqxuni{T_Z}(Z)\stackrel{f_{2!}}\to\SHXqxuni{T_2}(X_2).$$
For a morphism of tori $T' \r T$ (in particular the inclusion of a subtorus) with $T$ acting on $X$, we have 
\begin{equation}
\SHXqxuni{T}(X) \subset \SHXqxuni{T'}(X).
\label{eqn-SHquni inclusion tori}
\end{equation}
Moreover, there is a functor
\begin{equation}
\boxtimes : \SHXqxuni{T}(X) \t \SHXqxuni{T'}(X') \r \SHXqxuni{T \x T'}(X \x X').
\label{eqn-boxtimes SHquni}
\end{equation}
In particular, for fixed $T$ we obtain a lax symmetric monoidal functor (where $\St^T$ denotes stacks with a $T$-action and $T$-equivariant maps)
$$\Corr(\St^T) \r \Corr(\TAct, \TFix) \stackrel{\SHqxuni} \r \PrLSt.$$
That is: given a $T$-equivariant map $f$, the functors $f^\ast,f_!$ preserve $\SHTqxuni$. 
\xprop

\exam
If $T$ acts trivially on $X$, then functoriality for $(X, 1) \r (X, T) \r (X,1)$ implies 
\begin{equation}
\SHTqxuni(X) = \SH(X).
\label{eqn-SHquni trivial action}
\end{equation}
\xexam

\pf
To establish a plain functor taking values in $\Cat_\infty$ it is enough to check that for each correspondence as in \eqref{eqn-span TAct}, the standard functoriality $f_{2!} f_1^*$ on $\SH$ restricts to a functor on the subcategories of (quasi-)unipotent objects.
It suffices to do this separately for $(f_1, \id)$, $(\id_{X_1}, \gamma_1)$, and for $(f_2, \id)$.
The cases $(f_1, \id)$ and $(f_2, \id)$ amount to the assertion that the standard functors $f_1^*$ and $f_{2!}$ preserve the subcategories of (quasi-)unipotent objects, which holds by base change and continuity of these functors. Functoriality for $(\id_{X_1}, \gamma_1)$ is equivalent to the statement in \eqref{eqn-SHquni inclusion tori}. It holds by considering the composite $X \r X/_n T' \r X/_n T$.

The inclusion $\SHqxuni(X) \subset \SH(X)$ preserves colimits. This guarantees that $\SHqxuni$ takes values in $\PrLSt$.

Given the functoriality established so far, the lax symmetric monoidality of $\SHqxuni$ is equivalent to \eqref{eqn-boxtimes SHquni}. 
Indeed, $\boxtimes$ preserves $\SHqxuni$ since $q_n^* - \boxtimes q_{n'}^* - \simeq q_{n, n'}^* (- \boxtimes -)$ lands in $\SHXqxuni{T \x T'}(X \x X')$.
This is clear in the unipotent case.
In the quasi-unipotent case, it holds by \Cref{lemm-quotients finite etale isogeny} below, applied to the finite étale isogeny $\gamma = (n, n') : T \x T' \r T \x T'$.
\xpf

The following lemma, which was used above, shows that allowing quotients w.r.t.~finite étale isogenies does not lead to a larger category of quasi-unipotent motives.

\lemm
\label{lemm-quotients finite etale isogeny}
Let $\gamma : T' \r T$ be a finite étale isogeny (of split tori over $S$). 
For any $T$-action on $X$ (and the induced $T'$-action) we have 
$$\SHXquni{T'}(X) = \SHXquni{T}(X).$$
\xlemm

\exam
\label{exam-quasi-unipotent insensitive to powers}
In particular, this means that quasi-unipotent motives are insensitive to replacing any given $T$-action by its $n$-power, i.e., where the action is given by $t^n \cdot x$, for $n \in \calO(S)^\x$.
\xexam

\pf
The inclusion $\SHXquni{T}(X) \subset \SHXquni{T'}(X)$ holds by \eqref{eqn-SHquni inclusion tori}. We now show the converse.
Let $K := \ker \gamma \subset T'$.
We can choose $n \in \N \cap \calO(S)^\x$ such that $nK=0$. 
There is a group homomorphism $g : T \r T'$ such that $\gamma \circ g = [n]$, the $n$-multiplication on $T$.
For each $m \ge 1$, we get the following maps of stack quotients
$$X \stackrel{q_{nm}} \r X /_{mn} T \r X /_m T' \r X/_m T.$$
Writing $q'_m : X \r X /_m T'$, we have $\im (q'_m{}^{*}) \subset \im (q_{nm}^*)$, whence our claim.
\xpf

\defi
\label{defi-Pi quni}
Let $T$ act on $X$.
The right adjoint of the inclusion $\SHTqxuni(X) \subset \SH(X)$ 
will be denoted by $\Piqxuni$.
\xdefi

\rema
\label{rema-right adjoints}
For fixed $T$, the right adjoints of the functors $f_! := (f, \id_T)_!$ and of $f^* := (f, \id_T)^*$ (for a $T$-equivariant map $f$) are the restrictions of the usual right adjoints $f^!$ and $f_*$ to $\SHTqxuni$ (assuming that $f$ is representable of finite presentation for $f_\ast$). Indeed, these right adjoints preserve (quasi-)unipotent motives by smooth base change and are continuous by Lemma \ref{LemGeomComp}.

For morphisms $(f, \gamma)$ where $\gamma$ is not an isomorphism, the right adjoint $(f, \gamma)_*$ of $(f, \gamma)^*$ does \emph{not} agree with $f_*$. Instead, it is given by $\Piqxuni \circ f_*$. This will become very relevant in the study of (quasi-)unipotent nearby cycles, see \Cref{rema-explain Gamma ?}.
Informally, $(f, \gamma)_*$ is therefore the usual $f_*$ followed by forcing the object to become (quasi-)unipotent.
\xrema

\coro
\label{coro-localization SHquni}
If $U \stackrel j \r X \stackrel i \gets Z$ are complementary open and closed $T$-equivariant substacks, then some $F \in \SH(X)$ lies in $\SHqxuni(X)$ iff $j^* F \in \SHqxuni(U)$ and $i^* F \in \SHqxuni(Z)$.
\xcoro

\exam
For any stack $X$, we use the notation
\begin{equation}
\begin{tikzcd}
    X\x \Gm\arrow[r,"u"]\arrow[dr,"q"] & X\x\A^1\arrow[d,"p"] & X \arrow[l,swap,"0"]\arrow[dl,equal]\\
    & X. &
\end{tikzcd}
\label{eqn-localization Gm A1}
\end{equation}
The usual recollement situation holds for $\SHqxuni$, i.e., we have adjunctions
 \[\begin{tikzcd}
     \SHqxuni(X\x\Gm)\arrow[r,shift right=-5,"u_!"]\arrow[r,shift right=5,"u_\ast"] & \SHqxuni(X\x\A^1)\arrow[l,swap,"u^!\simeq u^\ast"] \arrow[r,shift right=-5,"0^\ast"] \arrow[r,shift right=5,"0^!"]&
     \SH(X). \arrow[l,swap,"0_\ast\simeq 0_!"] 
 \end{tikzcd}\]
 \xexam

\exam
\label{exam-quni on An}
Let $I$ be a finite set and consider $X \x \A^I$ with its standard $\Gm^I$-action.
Then $\SHXqxuni{\Gm^I}(X\x\A^I)$ is the presentable subcategory generated by $i_! \SHXqxuni{\Gm^J}(X\x\Gm^J)$, for all subsets $J \subset I$ (including $J = \emptyset$), where $i : X \x \Gm^J \x 0^{I \setminus J} \subset X \x \A^I$.
This follows from \Cref{coro-localization SHquni} and \eqref{eqn-SHquni trivial action} or more precisely its variant for the split inclusions $\Gm^J \subset \Gm^I$.
Therefore, objects in $\SHXqxuni{\Gm^I}(X\x\A^I)$ can be thought of as being \emph{stratified relative Artin--Tate}, with respect to the above stratification of $\A^I$.
The category $\SHqxuni(X\x\A^1)$ is the basis of the monodromic Verdier specialization system (cf.~\Cref{defi-specialization}).
\xexam

\rema
The tensor product preserves (quasi-)unipotent motives. More precisely, let $X$ be equipped with a $T$-action. Then $(X, T)$ is a coalgebra object in $\TAct$, with comultiplication $(X, T) \stackrel{(\Delta, \Delta)} \r (X^2, T^2)$. The lax symmetric monoidality of $\SHqxuni$ therefore turns $\SHTqxuni(X)$ into a symmetric monoidal subcategory of $(\SH(X), \t)$.
\xrema

We now prove that (quasi-)unipotent motives behave well with respect to products of tori.
This will be instrumental in computing nearby cycles in the presence of a contracting $\A^1$-action (\Cref{prop-compute Sp in contracting situation}).

\begin{lem}\label{lem2TorusAct}
    Suppose a product $T \x T'$ of two split tori acts on $X$. Then we have:
    \begin{align}
       \SHTqxuni(\mX)\cap \SHXqxuni{T'}(\mX)=\SHXqxuni{T \x T'}(\mX). \nonumber
    \end{align}
\end{lem}

\begin{proof}
     We will use the cartesian diagram below.
     Here $n, m \in \N \cap \calO(S)^\x$ and $\mX /_{(n,m)} (T \x T')$ denotes the quotient of $\mX$ by the action $(t, t') \cdot x := (t^n, t'^m) x$.
     (In the unipotent case $n=m=1$ throughout.)
    \[\begin{tikzcd}
\mX\arrow[r,"q_n"]\arrow[dr,"q_{n,m}''"]\arrow[d,"q'_{m}"] & \mX/_n T\arrow[d,"\bar{q}'_m"]\\
        \mX/_mT'\arrow[r,"\bar{q}_n"] & \mX/_{(n,m)}(T\x T').
    \end{tikzcd}\]
        
    The inclusion
    $$\SHXqxuni{T \x T'}(\mX) \subset \SHTqxuni(\mX)\cap \SHXqxuni{T'}(\mX)$$
    holds by \eqref{eqn-SHquni inclusion tori}. Hence it suffices to show that its right adjoint is conservative.

    For this, it suffices to see that $\Map(q_{n,m}''^* G, -) = \Map(G, (q''_{n,m})_* -)$, for $G \in \SH(X /_{(n,m)} (T \x T'))$ and $n, m \in \N \cap \calO(S)^\x$, forms a conservative family on $\SHTqxuni(\mX)\cap \SHXqxuni{T'}(\mX)$.
    Indeed, $q_{n,m}''^* G$ lies in $\SHXqxuni{T \x T'}(\mX)$ by \Cref{lemm-quotients finite etale isogeny}, applied to the isogeny $(n, m) : T \x T' \r T \x T'$.
    
    The functors $q_{n*}$ are, for all $n \in \N \cap \calO(S)^\x$, jointly conservative on $\SHXqxuni{T}(X)$.
    (Indeed, their left adjoints generate $\SHTqxuni(X)$.) 
    By \Cref{prop-functoriality SH quni} they restrict to $\SHTqxuni(\mX)\cap \SHXqxuni{T'}(\mX) \r  \SHXqxuni{T'}(X/_n T)$.
    
    On the latter category, the functors $(\bar q'_m)_*$, for all $m \in \N \cap \calO(S)^\x$, are again jointly conservative.
    Therefore the composites $(q''_{n,m})_* = (\bar q'_m)_* (q_n)_*$ are jointly conservative as requested.
    
    \end{proof}

\subsection{A contraction result}
\label{sect-contraction}

\defi 
Let $X$ be a stack. An \emph{admissible action} of (the multiplicative monoid) $\A^1$ is one where the natural map 
\begin{equation}
p : X \r \Fix(X) := \IHom^{\A^1}(\pt, X)
\label{eqn-maps Fix}
\end{equation}
(induced by $0 : \pt \r \A^1$) is representable and of finite presentation.
\xdefi

This condition is automatic for $X \in \AlgSp$. In this case we have an isomorphism $\Fix(X) \simeq X \x_{(0, \id), X \x X, \Delta} X$.
We have a natural map $0 : \Fix(X) \r X$ such that $p\circ 0\simeq \id$.

\begin{lem}\label{lem0p}
    Consider a stack $X$ with an admissible $\A^1$-action. On $\SHqxuni(X)$ (where quasi-unipotence is with respect to the action of $\Gm \subset \A^1$ on $X$), the natural map $p_\ast\to p_\ast 0_\ast 0^\ast\simeq 0^\ast$ (and similarly $0^!\to p_!$) is an isomorphism. 
\end{lem}

\exam
\label{exam-X A1}
The statement applies in particular to $X\x\A^1$ with its usual $\A^1$-action, with the maps $0:X\to X\x\A^1$ and $p:X\x\A^1\to X$.
\xexam

\begin{proof}
    A proof for the $\A^1$-action on $X\x\A^1$ and $\ell$-adic sheaves in the unipotent case was given in \cite[Lemme 6.1]{Verdiespecial}. A proof for general $\A^1$-actions and $D$-modules in the unipotent case was given in \cite[Theorem C.5.3]{Drinfeldcompgen}. This proof only uses the $\A^1_\mX$-homotopy axiom and the localization property and therefore applies to $\SH$, for stacks. We briefly recall this below, and explain how to deduce from it the quasi-unipotent case.
    \medskip

    We begin by proving the unipotent statement in the special case of \Cref{exam-X A1}, i.e., for $\SHuni(X\x\A^1)$. By using the localization sequence twice, $\SHuni(X\x\A^1)$ is generated by the image of $0_\ast$ and the image of $p^\ast$. By adjunction,
    $$p_\ast 0_\ast\to p_\ast 0_\ast 0^\ast 0_\ast\simeq p_\ast 0_\ast$$
    is the identity, hence the first morphism is an isomorphism. Similarly, using a lisse-Nisnevich atlas $Y\to X$ and the $\A^1$-homotopy axiom for algebraic spaces, $\Id\to p_\ast p^\ast$ is an isomorphism. By the compatibility of adjoints with composition, the composition
    $$\Id\to p_\ast p^\ast\to p_\ast 0_\ast 0^\ast p^\ast$$
    is the identity, hence the second map is an isomorphism. Then $p_\ast\to 0^\ast$ is an isomorphism on $\SHuni(X\x\A^1)$. Similarly, $0^!\to p_!$ is an isomorphism on $\SHuni(X\x\A^1)$. Indeed, by purity, $p^!\simeq p^\ast(1)[2]$ is fully faithful, hence $p_!p^!\to\Id$ is an isomorphism as well.
    As a consequence of the above, we note the existence of a cospecialization map $0^\ast\simeq p_\ast\to 1^\ast$ and a specialization map $1^!\to p_!\simeq 0^!$
    on $\SHuni(X \x \A^1)$.
    \medskip
    
    We now prove it for $\SHuni(X)$, for any $X$ with an admissible $\A^1$-action.
    Given $Y$ with $\Gm$-action and a map $f:X\x\A^1\to Y\x\A^1$ over $\A^1$ which is $\Gm\x\Gm$-equivariant up to some automorphism of $\Gm\x\Gm$, we have that $f_\ast p^!:\SHuni(X)\to \SHuni(Y\x\A^1)$ (here unipotence of the latter term is considered with respect to the $\A^1$ factor), so we have a specialization map:
    $$(f_1)_\ast \simeq 1^! f_\ast p^!\to 0^! f_\ast p^!\simeq (f_0)_\ast$$
    which is compatible with composition of $f$, and gives the identity $g_\ast=g_\ast$ when $f=g\x\id$. In particular, given $X$ with an admissible $\A^1$-action, consider the map $f:X\x\A^1\to X\x\A^1$ given by $(x,t)\mapsto (t\cdot x,t)$. Then $f_0=0\circ p$ and $f_1=\Id$. We then get a map $\Id\to 0_\ast p_\ast$ on $\SHuni(X)$. Notice that $f\circ (0\x \id)=0\times\id$, and $(p\x\id)\circ f=(p\x\id)$, hence the maps $0_\ast \to 0_\ast p_\ast 0_\ast \simeq 0_\ast$ and $p_\ast \to p_\ast 0_\ast p_\ast\simeq p_\ast$ are the identity. Hence we get an adjunction:
    $$p_\ast:\SHuni(X)\rightleftharpoons\SHuni(\Fix(X)):0_\ast$$
    with counit $p_\ast 0_\ast\simeq\id$, which means by definition of the adjoint that the map $p_\ast\to p_\ast 0_\ast 0^\ast\simeq 0^\ast$ is an isomorphism on $\SHuni(X)$. 

    We now extend it to $\SHquni(X)$, for any $X$ with an admissible $\A^1$-action.
    For $n\in\bN\cap\calO(S)^\x$, one can consider the map $f_n(x,t) := (t^n x, t)$. The functor $f_{n*} p^!$ maps $\SH^{n-\uni}(X)$, the full presentable subcategory generated by the image of $q_n^*$, to $\SHuni(X \x \A^1)$.
    Then the argument above gives an adjunction $(p_*, 0_*)$ on these categories, i.e., $p_* \simeq 0^*$ there. 
    Then, by definition and the continuity of $p_*$ (\Cref{LemGeomComp}\eqref{item-SHomega}), $p_\ast\to p_\ast 0_\ast 0^\ast\simeq 0^\ast$ is an isomorphism on $\SHquni(X)$. The proof that $0^!\to p_!$ is an isomorphism on $\SHquni(X)$ is done by replacing $\ast$ by ! throughout.
\end{proof}

\coro\label{coro-q_*}
On $\SHqxuni(X\x\Gm)$, we have an isomorphism $q_\ast\simeq q_![1]$.
\xcoro

\pf
With the notation from \eqref{eqn-localization Gm A1}, consider the localization cofiber sequence:
$$\id \to u_\ast u^!\to 0_\ast 0^![1].$$
Postcomposing with $p_\ast$ and precomposing with $u_!$, one gets the cofiber sequence
$$p_\ast u_!\to q_\ast \to 0^!u_![1].$$
The functor $u_!$ maps $\SHqxuni(X\x\Gm)$ to $\SHqxuni(X\x\A^1)$, so the isomorphisms $p_\ast\simeq 0^\ast$ and $0^!\simeq p_!$ of \Cref{lem0p} imply $p_* u_! = 0$ (on $\SHqxuni(X \x \Gm)$) while the third term is $p_!u_![1]\simeq q_![1]$, whence the claim.
\xpf

\subsection{The categorical Künneth formula for quasi-unipotent objects}

In the following statement we will also consider the étale variant of the stable homotopy category, $\SH_\et$. Everything in  \Cref{sect-defn basic,sect-contraction} carries over verbatim for $\SH_\et$.
Recall the following compact generation property. 
If $S$ is \emph{locally étale finite} in the sense of \cite[Definition~5.8]{Bachmann:Rigidity} (for example of finite type over a field $k$ with $\mathrm{cd}(k(\sqrt{-1})) < \infty$ such as any separably closed field, finite field, number field or also the reals \cite[2.13, 2.14, 5.9]{Bachmann:Rigidity}), then $\SH_\et(S)$ is compactly generated by $f_\sharp \un_X(m)$, where $f : X \r S$ is smooth with $\mathrm{cd}(X) < \infty$. See \cite[Corollary~5.7]{Bachmann:Rigidity}. Note that the latter extra condition is not present for compact generators in the category $\SH(S)$ (cf.~\Cref{LemGeomComp}).

\lemm\label{Lem-Kun}
For any split torus $T$, the Künneth map:
\begin{align}
\SH(X)\otimes_{\SH(S)}\SH^\uni(T)\to \SH^\uni(X\x T)
\end{align}
is an equivalence. After étale localization, the Künneth map:
\begin{align}\label{KunAT}
\SH_\et(X)\otimes_{\SH_\et(S)}\SH_\et^\quni(T)\to \SH_\et^\quni(X\x T)
\end{align}
is an equivalence, provided $S$ is locally étale finite.
\xlemm

\pf
For $n\in \bN\cap\calO(S)^\times$, we denote by $\SH^{n-\uni}(X\times T) \subset \SH(X\x T)$ the subcategory generated by $(q_n)^\ast$. 
We claim that the Künneth maps
\begin{align}
\SH_\et(X)\otimes_{\SH_\et(S)}\SH_\et^{n-\uni}(T)\to \SH_\et^{n-\uni}(X\x T)
\end{align}
are equivalences. 
This claim implies the statement about $\SH_\et$ since $\SHquni_\et(X \x T) = \colim_{\PrLStomega} \SH^{n-\uni}_\et(X \x T)$ and the inclusions $\SH^{n-\uni}_\et(X \x T) \subset \SH^{mn-\uni}_\et(X \x T)$ are $\SH_\et(S)$-linear.

We now verify the claim. For $\SH_\et$, the étale map $v_n : X\to (X \x T)/_n T = X\x (T/_n T)$ satisfies descent, hence $\SH_\et(X\x T/_n T)$ is generated by $(v_n)_!$. By base change in the following cartesian diagram
\[\begin{tikzcd}
X\x T\arrow[r,"e_n"]\arrow[d,"q"] & X\x T\arrow[d,"q_n"]\\
X\arrow[r,"v_n"] & X\x T/_n T
\end{tikzcd}\]
we have that $\SH_\et^{n-\uni}(X\x T)$ is generated by $(e_n)_! q^\ast$. We have the following adjunction:
$$ (e_n)_! q^\ast :\SH_\et(X)\rightleftharpoons \SH_\et^{n-\uni}(X\x T): q_\ast (e_n)^!.$$
We conclude that the right adjoint is conservative.
Moreover, when $T=\Gm^r$, $r$ successive applications of \Cref{coro-q_*} give $q_\ast (e_n)^!\simeq q_!(e_n)^\ast[r]$, so in particular the right adjoint preserves colimits.
The isomorphism $q_* e_n^! e_{n!} q^* \simeq q_* e_n^! e_{n!} q^* \un \t -$ and the Barr--Beck--Lurie monadicity theorem give an equivalence
$$ \SH_\et^{n-\uni}(X\x T)\simeq \Mod_{q_\ast (e_n)^!(e_n)_! q^\ast\un_X}(\SH_\et(X))$$
for any $X$, including for $X=S$.
By \cite[Theorem~4.8.4.6]{Lurie2017HigherAlgebra}, we get an equivalence
$$ \SH_\et(X)\otimes_{\SH_\et(S)}\Mod_{q_\ast (e_n)^!(e_n)_! q^\ast\un_S}(\SH_\et(S))\simeq \Mod_{q_\ast (e_n)^!(e_n)_! q^\ast\un_X}(\SH_\et(X))$$
which gives the Künneth functor under the monadicity equivalences above.\medskip

The case of unipotent motives (in $\SH$) is the case $n=1$ above: in this case, $e_n=\Id$, and the argument works without étale descent.
\xpf

For $\SH$ (as opposed to $\SH_\et$) we now show that there is no categorical Künneth formula for \emph{quasi-unipotent} motives.
This failure is the reason for defining $\SHquni$ as we did in \Cref{defquni} above, as suggested in \cite{Ayoub2017MotivesOR} and \cite{ivorra2023nearby}.

\lemm\label{lemm-Kunneth not essentially surjective}
Suppose that $S=\Spec(k)$ for $k$ a field of exponential characteristic $p$. The Künneth map
\begin{align}
\SH[1/p](X)\otimes_{\SH[1/p](k)}\SH[1/p]^\quni(T)\stackrel \boxtimes \r \SH[1/p]^\quni(X\x T)\label{KunnethQuni}
\end{align}
is fully faithful but \emph{not} an equivalence.
Specifically, for $n$ prime to $p$ ($n \ge 2$), consider the map $p_n:\Gm\x\Gm\to\Gm\x\Gm$ given by $(s,t)\mapsto (s,st^n)$. Then $(p_n)_\ast \un\in \SH[1/p]^\quni(\Gm\x\Gm)$, but it does not lie in the left-hand subcategory (for $X = T = \Gm$).
\xlemm

\pf
The full faithfulness follows from \cite[Remark~4.7]{richarz2025categorical}.
The containment $(p_n)_\ast \un \in \SH[1/p]^\quni(\Gm \x \Gm)$ holds by functoriality of $\SHquni$, for the weight-$n$ action on the target of $p_n$ (on the second factor), and \Cref{exam-quasi-unipotent insensitive to powers}.

We will now show the stronger result that, for $\ell$ a prime dividing $n$ (in particular, $\ell\neq p$), in $D := \DM(\Gm\x\Gm,\bF_\ell)$, $(p_n)_\ast \un$ does not lie in the cocomplete category generated by objects of the form $F\boxtimes G$, for $F, G \in \DM(\Gm,\bF_\ell)$. 
Suppose the contrary. By compactness, it would lie in the \emph{thick} subcategory $D'$ generated by objects of the form $F\boxtimes G$ for $F,G$ compact. 
We claim that it would have to be a direct summand of a sum of such objects. 
We now prove this claim using the following purity argument. Recall from \cite[Theorem 2.1.3]{BondarkoIvanov:Chow} that $\DM(-,\bF_\ell)^\omega$ has a weight structure $w$, with heart being the category of Chow motives (\ie, retracts of objects of the form $f_!\un(c)[2c]$ for $f:Y\to X$ proper and $Y$ regular). Then $D'$ is the thick subcategory generated by objects of the form $F\boxtimes G$, for $F,G$ pure of weight $0$, which are themselves in the heart of $\DM(-,\bF_\ell)^\omega$. The subcategory of sums of such $F\boxtimes G$ is then negative (in the sense of \cite[Definition~4.3.1(1)]{bondarko2010weight}, \ie the $\mathrm{Ext}^{>0}$ between two such objects vanishes) and generates $D'$. 
Hence, by Bondarko's theorem \cite[Theorem 4.3.2]{bondarko2010weight}, there is a unique weight structure $w'$ on $D'$, whose heart is given by direct factors of direct sums of such $F\boxtimes G$. Notice that $(D')^{w'\leq 0}\subset D^{w\leq 0} \cap D'$, and $(D')^{w'\geq 0}\subset D^{w\geq 0} \cap D'$. 
The orthogonality relations imply the reverse inclusions so that $w'=w|_{D'}$. 
This means that $(p_n)_\ast \un \in D'^{w = 0}$, confirming the above claim.
\medskip 

Under the étale realization, $(p_n)_\ast \un$ would be a direct factor of a sum of exterior products of complexes of étale sheaves. The same is true after base change to an algebraic closure of $k$, hence we can assume that $k$ is algebraically closed. As $p_n$ is finite étale, $(p_n)_\ast \un$ is an étale sheaf, hence, if it is a direct summand of $\bigoplus_{i}F_i\boxtimes G_i$, it is a direct summand of:
$$H^0(\bigoplus_iF_i\boxtimes G_i)\simeq \bigoplus_{i,j}H^j(F_i)\boxtimes H^{-j}(G_i).$$ Then we can assume that $(p_n)_\ast \un$ is a direct summand of a sum of exterior products of étale sheaves. Writing $n=\ell^v\cdot m$, with $m$ prime to $\ell$, we notice that $(p_{\ell^v})_\ast\un$ is a direct factor of $(p_n)_\ast \un$ (indeed, $p_n=p_{\ell^v}\circ(\id\x e_m)$, and the trace map $\un\to(e_m)_\ast\un\to\un$ is multiplication by $m$, which is invertible in the coefficients). Hence we can assume that $n=\ell^v$.\medskip

Write $(p_n)_\ast \un$ as a direct factor of $\bigoplus_{i}F_i\boxtimes G_i$, and consider a dense open $U$ (resp. $U'$) of $\Gm$ on which the $F_i$ (resp. $G_i$) are local systems. The restriction of the $n$-th power map over $U$ (resp. $U'$) gives a surjective map from $\pi_1(U)$ (resp. $\pi_1(U')$) to $\mu_n$. Choose a lift $\sigma$ (resp. $\sigma'$) of a generator $\xi$ of $\mu_n$. Under this, the $F_i$ (resp. $G_i$) give quasi-unipotent representations $V_i$ (resp. $V'_i$) of $\bZ$, and $(p_n)_\ast \un$ gives a quasi-unipotent representation $V$ of $\bZ\x\bZ$, which is a direct factor of $\bigoplus_i V_i\boxtimes V'_i$ (note that $\pi_1(U\x U')\to{}\pi_1(U)\x\pi_1(U')$ is surjective, as $k$ is algebraically closed). We have $V\simeq\bF_\ell[\mu_n]{}\simeq\bF_\ell[x]/x^n$ with $x=\xi-1$, where $\sigma$ (resp. $\sigma'$) acts by multiplication by $\xi^{-1}$ (resp. $\xi$) (this is obvious after applying the automorphism $\alpha:(s,t)\mapsto (s,s^{-1}t)$, such that $\alpha\circ p_n=\id\x e_n$). As $V$ is unipotent, up to decomposing $V_i,V'_i$ as a direct sum of their unipotent and non-unipotent parts, we can assume that they are unipotent. Up to decomposing $V_i$, $V'_i$ further, we can assume that $\sigma$ (resp. $\sigma'$) acts on them by a Jordan block, hence that $V_i\boxtimes V'_i$ is indecomposable: as $V$ is itself indecomposable, there is by Krull--Schmidt an $i$ such that $V\simeq V_i\boxtimes V'_i$. Then we have $\bF_\ell[x]/x^n\simeq$$\bF_\ell[y,z]/(y^{a},z^{b})$, where $\sigma$ (resp. $\sigma'$) acts by multiplication by $1+y$ (resp. $1+z$), which is impossible: $\sigma$ acts by one Jordan block of size $n$ on the left and by $b$ blocks of size $a$ on the right, so $b=1$.
By symmetry we also get $a=1$, so $n=1$.\xpf

\section{Convolution product and exponential objects}

The sum and product maps $$\add, \mult :\A^1\x\A^1\to\A^1$$
endow $\A^1$ with two monoid structures. In this section, we will study the effect of the resulting convolution functors on (quasi-)unipotent motives and their exponential variants.

\subsection{Additive and multiplicative convolution}

\defi
\label{defi-convolution}
We consider the following convolution product functors:
$$\boxplus:\SH(X\x\A^1)\otimes\SH(Y\x\A^1)\overset{\boxtimes}{\to}\SH(X\x Y\x\A^1\x\A^1)\overset{\add_\ast}{\to}\SH(X\x Y\x\A^1)$$
$$\boxdot:\SH(X\x\A^1)\otimes\SH(Y\x\A^1)\overset{\boxtimes}{\to}\SH(X\x Y\x\A^1\x\A^1)\overset{\mult_\ast}{\to}\SH(X\x Y\x\A^1)$$
\xdefi

\rema
\label{rema-nice one}
We have defined the convolution product with $\add_\ast,\mult_\ast$ (which is the necessary choice in the context of nearby and vanishing cycles) rather than $\add_!,\mult_!$. 
On the full category $\SH$, the above functors $\boxplus$, $\boxdot$ do not commute with $(f\x\id)^\ast$, $(f\x\id)_!$ (for $f : X \r Y$), but restricted to quasi-unipotent objects the discrepancy disappears: the contraction Lemma \ref{lem0p} gives an extra adjointness that forces certain base change morphisms to be isomorphisms, as shown in the following proposition.
This idea will be used repeatedly in the sequel.
\xrema

\propp
\label{prop-SHquni ring structure}
The above operations restrict to:
$$\boxplus:\SHqxuni(X\x\A^1)\otimes\SHqxuni(Y\x\A^1)\to\SHqxuni(X\x Y\x\A^1)$$
$$\boxdot:\SHqxuni(X\x\A^1)\otimes\SHqxuni(Y\x\A^1)\to\SHqxuni(X\x Y\x\A^1)$$
which are associative. Given $f:X\to X'$, and $g: Y \r Y'$, consider the functors:
$$f^\ast:=(f\x\id)^\ast:\SHqxuni(X'\x\A^1)\to \SHqxuni(X\x\A^1)$$
$$f_!:=(f\x\id)_!:\SHqxuni(X\x\A^1)\to \SHqxuni(X'\x\A^1)$$
Then the Künneth maps
\begin{eqnarray*}
(f\x g)^\ast(-\boxplus-) & \to & f^\ast - \boxplus g^\ast - \\
(f\x g)_!(-\boxplus-) & \to & f_!- \boxplus g_! - 
\end{eqnarray*}
(and similarly for $\boxdot$) are isomorphisms.
\xprop

The proof of \Cref{prop-SHquni ring structure} will use two preparatory statements.
We first compare the difference between the additive convolution using !- and *-pushforward.
This is very similar to \cite[§4.4, Lemma~1]{KontsevichSoibelman:Cohomological} or \cite[Lemma~2.4.7]{FresanJossen:ExponentialMotives}. The geometric proof idea of loc.~cit. works for quasi-unipotent object in any $\A^1$-invariant six-functor formalism, as we explain for the reader's convenience.

\lemm\label{lemCompConvol!*}
In $\SHqxuni$, the cofiber of the map $\add_!(\boxtimes)\to \add_\ast(\boxtimes)$ lies in the image of $p^\ast$, \ie, is constant in the $\A^1$ direction.
\xlemm

\pf
Consider the subtorus $T\simeq\Gm$ of weight $(0,1)$ inside $\Gm\x\Gm$. We have
\begin{align}
    \boxtimes:\SHqxuni(X\x\A^1)\x\SHqxuni(Y\x\A^1)&\to\SHXqxuni{\Gm\x\Gm}(X\x Y\x\A^1\x\A^1)\nn\\
    &\subset \SHXqxuni{T}(X\x Y\x\A^1\x\A^1),
\end{align}
hence it suffices to prove that the cofiber of $\add_!\to\add_\ast$ on $$\SHXqxuni{T}(Z\x\A^1\x\A^1)$$ lies in the image of $p^\ast$ for any $Z$. For this, we consider a compactification of $\add$ (we do not write the $Z$ factor for clarity in the following, \ie we work over $Z$):
\[\begin{tikzcd}
    \A^1\x\A^1\arrow[r,"\alpha"]\arrow[dr,"\add"] & \bP^1\x\A^1\arrow[d,"\pr_2"] & \infty\x\A^1\arrow[l,swap,"\beta"]\arrow[dl,equal]\\
    & \A^1 &
\end{tikzcd}\]
where $\alpha:(s,t)\mapsto ([s:1],s+t)$. 
The upper line is a complementary open-closed decomposition, and $\pr_2$ is proper. Applying $(\pr_2)_!\simeq (\pr_2)_\ast$ to the left and $\alpha_\ast$ to the right of the localization cofiber sequence:
$$\alpha_!\alpha^\ast\to\Id\to \beta_\ast\beta^\ast$$
we get the cofiber sequence:
$$\add_!\to\add_\ast\to \beta^\ast\alpha_\ast$$
Hence it suffices to prove that 
$$\beta^\ast\alpha_\ast:\SHXqxuni{T}(\A^1\x\A^1)\to\SH(\A^1)$$
 takes values in the image of $p^\ast$. For this, we can restrict to an open neighborhood of $\infty\x\A^1$ in $\bP^1\x\A^1$. Consider the coordinate $w=1/s$ on the open neighborhood $\A^1\subset\bP^1$ of $\infty$, and the coordinate $u=s+t$ on $\A^1$ and denote $\phi=wu-1$, such that: 
$$\phi\circ\alpha|_{\Gm\x\A^1}=t/s$$
and consider $U:=\A^1\x\A^1-\phi^{-1}(0)$. Then $U$ is a neighborhood of $\infty\x\A^1$, given by the equation $w=0$, and its open complement is $\alpha':\Gm\x\Gm\to U$ given by $\alpha':(s,t)\mapsto (w=1/s,u=s+t)$. Then it suffices to show that $(\beta')^\ast(\alpha')_\ast$ takes values in the image of $p^\ast$ on $\SHXqxuni{T}(\Gm\x\Gm)$. 
It is enough to prove this for generators obtained by pullback along the weight-$n$ action (for $n\in\calO(S)^\x$). On $Z\x\Gm\x\Gm$, we can use the coordinates $w=1/s,\phi=t/s$, such that $T$ acts on the second variable.

The quotient by the weight-$n$ action is $w\x q_n\circ\phi:\Gm\x\Gm\to \Gm \x B\mu_n$. We then get the following cartesian diagram:
\[\begin{tikzcd}
    \Gm\x\Gm\arrow[r,"\alpha'"]\arrow[d,"w\x q_n\circ\phi"] & U\arrow[d,"w\x q_n\circ\phi"] & \infty\x\A^1\arrow[l,swap,"\beta'"]\arrow[d]\\
    \Gm\x B\mu_n\arrow[r] & \A^1\x B\mu_n & \infty\x B\mu_n\arrow[l]
\end{tikzcd}\]
where the right vertical arrow factorizes through $p:\A^1\to Z$ as $\phi=uw-1=-1$ is constant on the locus $w=0$. The map $w\x q_n\circ\phi:U\to \A^1 \x B\mu_n$ is smooth. 
Indeed, its base change along the atlas $\A^1 \x \Gm \to \A^1\x B\mu_n$ is the map $U\x\Gm\to \A^1\x\Gm$ which acts as $(w,u,\lambda)\mapsto (w,\lambda^n(wu-1))$, which is smooth as $n\in \calO(S)^\x$. Then, by smooth base change in the above diagram, we get that $(\beta')^\ast(\alpha')_\ast(w\x q_n\circ\phi)^\ast F$ is in the image of $p^\ast$ for any $F\in \SH(\Gm\x B\mu_n)$, which finishes the proof.
\xpf

We next show that $\add_*$ commutes with all functors in sight, provided one works with (quasi-)unipotent motives.

\lemm
\label{lemm-add commutes}
Let $Z$ be a stack. When restricted to $\SHXqxuni{\Gm\x\Gm}(Z\x\A^1\x\A^1)$, the following natural maps are isomorphisms:
\begin{enumerate}
\item \label{item-add pullback} $h^* \add_* \r \add_* h^*$, for any map $h : Z' \r Z$,
\item \label{item-add pushforward} $f_! \add_* \r \add_* f_!$ for any map $f : Z \r Z'$,
\item \label{item-add box} $(\add_* - ) \boxtimes - \r \add_* (- \boxtimes -)$, where the second argument is in $\SH(W)$, for $W \in \St$.
\end{enumerate}
\xlemm

\pf
We write $F$ for one of the functors $h^*$, $f_!$ or $- \boxtimes N$ (for a fixed object $N$ in \eqref{item-add box}).
By \Cref{prop-functoriality SH quni}, $F$ preserves $\SHqxuni$. 
Write $p : Z \x \A^1 \r Z$ for the projection.
Consider the natural map $\epsilon : F \add_* \r \add_* F$.

First, $\cofib(\epsilon)$ lies in the image of $p^*$ since $F$ commutes with $\add_!$ and since $\cofib(\add_! \r \add_*) \in \im (p^*)$ (\Cref{lemCompConvol!*}) and $p^*$ commutes with $F$.

Second, we claim that $p_* \epsilon$ is an isomorphism. By homotopy invariance ($p_* p^* \simeq \id$), this will imply that $\epsilon$ is an isomorphism.
Let $\pi := p \circ \add : Z \x \A^1 \x \A^1 \r Z$ be the projection.
Consider the composite
$$F \pi_*  = F p_* \add_*  \stackrel{\epsilon'} \r p_* F \add_*  \stackrel{p_* \epsilon} \r p_* \add_* F  = \pi_* F .$$
We claim that $\epsilon'$ and the composite are isomorphisms.
Indeed, the diagonal multiplicative action of $\A^1$ on $\A^1 \x \A^1$ has fixed point $(0,0)$, and $\pi_* \simeq (0,0)^*$ (on quasi-unipotent objects, \Cref{lem0p}) does commute with $F$.
Similarly, as $\add$ is equivariant for the diagonal action of $\Gm \subset \A^1$, $\im (\add_*|_{\SHqxuni}) \subset \SHqxuni(Z \x \A^1)$ by \Cref{rema-right adjoints}, and applying \Cref{lem0p} again gives $p_* \simeq 0^*$.
\xpf

\pf[Proof of \Cref{prop-SHquni ring structure}]
The functor $\boxtimes$ preserves $\SHqxuni$ by \eqref{eqn-boxtimes SHquni}. 
\Cref{rema-right adjoints} gives
$$\SHXqxuni{\Gm\x\Gm}(-\x\A^2) \stackrel{\eqref{eqn-SHquni inclusion tori}}\subset \SHXqxuni{\Delta_{\Gm}}(- \x \A^2) \stackrel{\add_*} \r \SHqxuni(-\x\A^1).$$
$$\SHXqxuni{\Gm\x\Gm}(-\x\A^2) \subset \SHXqxuni{1 \x \Gm}(- \x \A^2) \stackrel{\mult_*} \to \SHqxuni(X\x Y\x\A^1).$$
\medskip
The Künneth maps are the following exchange maps:
\begin{align}
(f\x g\x\id)^\ast(\id\x\add)_\ast(-\boxtimes-)&\to (\id\x\add)_\ast (f\x\id \x g\x\id)^\ast (-\boxtimes-)\nn\\
&\simeq (\id\x\add)_\ast((f\x\id)^\ast\boxtimes (g\x\id)^\ast)\nn\\
(f\x g\x\id)_!(\id\x\add)_\ast(-\boxtimes-)&\to (\id\x\add)_\ast (f\x\id \x g\x\id)_! (-\boxtimes-)\nn\\
&\simeq (\id\x\add)_\ast((f\x\id)_!\boxtimes (g\x\id)_!)
\label{eqn-add box}
\end{align}
A priori, $\boxplus$ is only lax associative, i.e., there are morphisms
\[\begin{tikzcd}[sep=small]
(-\boxplus-)\boxplus-\arrow[r,equal] & \add_\ast(\add_\ast(-\boxtimes-)\boxtimes -)\arrow[r] & \add_\ast(\add\x\Id)_\ast((-\boxtimes-)\boxtimes-)\arrow[d,"\simeq"]\\
-\boxplus(-\boxplus-)\arrow[r,equal] & \add_\ast(-\boxtimes\add_\ast(-\boxtimes-))\arrow[r] & \add_\ast(\Id\x\add)_\ast(-\boxtimes(-\boxtimes-))
\end{tikzcd}\]
All these maps are isomorphisms (for quasi-unipotent inputs) by 
\Cref{lemm-add commutes}.

The assertions for $\boxdot$ are proven similarly: we have similar exchange maps as above.
It suffices to show that $\mult_\ast$ commutes with base change and $\boxtimes$ on $\SHXquni{\Gm\x\Gm}(Z\x\A^1\x\A^1)$. Using the localization sequence, one has to deal with objects in the image of $(0\x\id)_!,(\id\x 0)_!,(u\x u)_*$. 
As $!$-pushforwards commute with base change and $\boxtimes$, it suffices to prove that $\mult_\ast$ commutes with base change and $\boxtimes$ on $\SHXquni{\Gm\x\Gm}(Z\x 0\x\A^1)$, $\SHXquni{\Gm\x\Gm}(Z\x\A^1\x 0)$ and $\SHXquni{\Gm\x\Gm}(Z\x\Gm\x\Gm)$.
On $0\x\A^1$ and $\A^1\x 0$, $\mult_\ast$ is identified with $p_\ast\simeq 0^\ast$, hence the first two cases hold, and we are reduced to studying $\mult_\ast$ on $\SHXquni{\Gm\x\Gm}(Z\x\Gm\x\Gm)$.
Up to the change of variables $(s,t)\mapsto (s\cdot t,t)$, $\mult$ is identified with the projection $q:(Z\x\Gm)\x\Gm\to Z\x\Gm$, and $\SHXquni{\Gm\x\Gm}(Z\x\Gm\x\Gm)\subset \SHquni((Z\x\Gm)\x\Gm)$ (where quasi-unipotence is considered with respect to the last variable). By \Cref{coro-q_*}, there is a functorial isomorphism $q_\ast\simeq q_![1]$ on $\SHquni((Z\x\Gm)\x\Gm)$, and the latter commutes with base change and $\boxtimes$, so we are done.
\xpf

\propp\label{prop6funConv}
The functoriality of $\SHqxuni(-\x\A^1)$ with the additive convolution product $\boxplus$ (resp.~multiplicative convolution $\boxdot$) is encoded by a (resp.~nonunital) lax symmetric monoidal functor:
$$\SHqxuni(-\x\A^1)^{\ast,\boxplus}_!,\SHqxuni(-\x\A^1)^{\ast,\boxdot}_!:\Corr(\St)\to \PrLSt$$
It sends a stack $X$ to $\SHqxuni(X\x\A^1)$, a span $X\overset{f}{\leftarrow}Z\overset{g}{\to}Y$ to:
$$g_!f^\ast:=(g\x\id)_!(f\x\id)^\ast:\SHqxuni(X\x\A^1)\to \SHqxuni(Y\x\A^1)$$
and the (resp.~nonunital) lax symmetric monoidal structure is given by:
$$\boxplus,\boxdot:\SHqxuni(X\x\A^1)\otimes \SHqxuni(Y\x\A^1)\to \SHqxuni((X\x Y)\x\A^1)$$
\xprop

\pf
We write the proof for $\boxplus$: the proof for $\boxdot$ is similar, up to two differences: we work over $\Corr(\TAct, \TFix)$ rather than $\Corr(\St^{\Gm})$ and we work over $\Surj \subset \Fin_\ast$ (the subcategory of surjective maps, to account for non-unital structures; see \cite[Section 5.4.4]{Lurie2017HigherAlgebra}).\medskip

Consider the underlying lax symmetric monoidal functor $\SH^{\qxuni,\ast,\boxtimes}_!:\Corr(\St^{\Gm}) \to \Cat_\infty$ of \Cref{prop-functoriality SH quni}, and its cocartesian unstraightening $\int \SH^{\qxuni,\ast,\boxtimes}_!\to \Corr(\St^{\Gm})^\otimes$, which is a cocartesian map of cocartesian fibrations over $\Fin_\ast$. The functors are given by $g_!f^\ast$, and the monoidal structure by $\boxtimes$. We denote its fiberwise opposite over $\Fin_\ast$ by $\int \SH^{\qxuni,!,\boxtimes}_?\to \Corr(\St^{\Gm})^{\opp,\otimes}$. Its fiber over $\{1\}\in \Fin_\ast$ is $\int \SH^{\qxuni,!}_?\to \Corr(\St^{\Gm})^{\opp}$, the unstraightening of $\SH^{\qxuni,!}_?$; however, $\int \SH^{\qxuni,!,\boxtimes}_?$ in itself is not the unstraightening of a lax symmetric monoidal functor, as the Künneth maps for $f_? g^!$ with respect to $\boxtimes$ are in general not isomorphisms.\medskip

As was used above, $(\A^1, \add)$ is an algebra object in $\St^{\Gm}$ and therefore an algebra object in $\Corr(\St^{\Gm})^\opp$. One gets a lax symmetric monoidal functor $-\x\A^1:\Corr(\St)^{\opp}\to \Corr(\St^{\Gm})^{\opp}$. Define the pullback:
\[\begin{tikzcd}
\int \SH^{\qxuni,!,\boxplus}_\ast(-\x\A^1)\arrow[r]\arrow[d] & \int \SH^{\qxuni,!,\boxtimes}_?\arrow[d]\\
\Corr(\St)^{\otimes,\opp}\arrow[r,"-\x\A^1"] & \Corr(\St^{\Gm})^{\otimes,\opp}.
\end{tikzcd}\]
The fiber of the left map over $X$ is $\SHqxuni(X\x\A^1)$. The functors are given by $(f\x\id)_\ast(g\x\id)^!$ (by \Cref{rema-right adjoints}, for $f$ representable and of finite presentation). Hence the fiber over $1\in\Fin_\ast$ of the left map is $\int \SH^{\qxuni,!,\boxplus}_\ast(-\x\A^1)\to \Corr(\St)^{\otimes,\opp}$, the unstraightening of $\SH^{\qxuni,!,\boxplus}_\ast$. 
As $\add$ is $\Gm$-equivariant we have $\add_?\simeq\add_\ast$ (\Cref{rema-right adjoints}), hence the symmetric monoidal direction is given by $\boxplus:=\add_\ast(-\boxtimes-)$. As before, it does not unstraighten to a lax monoidal functor as the Künneth maps for $(f\x\id)_\ast(g\x\id)^!$ with respect to $\boxplus$ are in general not isomorphisms.\medskip

The fact that $\boxplus$ preserves $\SHqxuni(-\x\A^1)$ and is associative on it (\Cref{prop-SHquni ring structure}), and moreover that the unit $\un_0\in\SHqxuni(\A^1)$ satisfies $-\boxplus\un_0\simeq\id\simeq \un_0\boxplus-$ shows that $\int\SH^{\qxuni,!,\boxplus}_\ast(-\x\A^1)\to \Corr(\St)^{\otimes,\opp}$ is a map of cocartesian fibrations over $\Fin_\ast$.
Consider its fiberwise opposite, which we denote by $\int\SH^{\qxuni,\ast,\boxplus}_!(-\x\A^1)\to \Corr(\St)^\otimes$, which is a map of cocartesian fibrations over $\Fin_\ast$.\medskip

By \Cref{prop-SHquni ring structure}, $(f\x\Id)^\ast,(f\x\Id)_!$ preserve $\SHqxuni(-\x\A^1)$
and satisfy the Künneth formula with respect to $\boxplus$. This shows that $\int\SH^{\qxuni,\ast,\boxplus}_!(-\x\A^1)\to \Corr(\St)^\otimes $ is a cocartesian fibration, which we straighten to a lax symmetric monoidal functor $\SH^{\qxuni,\ast,\boxplus}_!\to \Cat_\infty$.\medskip

It sends $X$ to $\SHqxuni(X\x\A^1)$ which is in $\PrLSt$, spans $(f,g)$ to $(g\x\Id)_!(f\x\Id)^\ast$ which are morphisms in $\PrLSt$, and its lax monoidal structure is $\boxplus:=\add_\ast(-\boxtimes-)$, which is a morphism in $\PrLSt$ by Lemma \ref{LemGeomComp} as $\add$ is representable of finite presentation. Then, as $\PrLSt$ is a suboperad of $\Cat_\infty$, $\SH^{\qxuni,\ast,\boxplus}_!$ factors through $\PrLSt$.
\xpf

\subsection{Exponential objects}

For the additive Thom--Sebastiani theorem for vanishing cycles (\Cref{coro-vanishing TS add}) we will use the rudiments of the category of exponential motives, defined in \cite{FresanJossen:ExponentialMotives,Gallauer2022ExponentiationOC,CassHoveScholbach:Exponential} as
$$\SH_{\exp}(X \x \A^1) := \SH(X \x \A^1) / p^* \SH(X).$$
By \cite[Lemma~4.4]{Gallauer2022ExponentiationOC}, the composite
\begin{equation}
\SH_{\exp,*}(X \x \A^1) := \ker p_* \stackrel \iota \hookrightarrow \SH(X \x \A^1) \stackrel \pi \twoheadrightarrow \SH_{\exp}(X \x \A^1)
\label{eqn-inclusion projection}
\end{equation}
is an equivalence (of stable presentable \ii-categories) and the inclusion $\iota$ admits a left adjoint given by
\begin{equation}
P_{\exp} := \cofib(p^* p_* \r \id) : \SH(X \x \A^1) \r \ker p_* \ (\subset \SH(X \x \A^1)).
\label{eqn-P exp}
\end{equation}
Below, we mostly consider the (quasi-)unipotent variants
\begin{eqnarray*}
\SHqxuni_{\exp,*}(X \x \A^1) & := & \ker p_*|_{\SHqxuni(X \x \A^1)}, \\ 
\SHqxuni_{\exp}(X \x \A^1) & := & \SHqxuni(X \x \A^1) / p^* \SH(X).
\nonumber\end{eqnarray*}
\medskip

\propp\label{prop6funConvexp}
The categories of exponential (quasi-unipotent) motives have the following properties regarding the additive convolution product:
\begin{enumerate}
    \item \label{item-blah 1}
The assignment $X \mapsto \SHqxuni_{\exp}(X \x \A^1)$ is part of a lax symmetric monoidal functor $\Corr(\St) \r \PrLSt$.
Moreover, the quotient maps $\pi$ in \eqref{eqn-inclusion projection} constitute a map of lax symmetric monoidal functors 
$$\SHqxuni(- \x \A^1)^{*,\boxplus}_! \stackrel \pi \twoheadrightarrow \SHqxuni_{\exp}(- \x \A^1)^{*,\boxplus}_!.$$
Equivalently, the projector $P_{\exp} : \SHqxuni(- \x \A^1)^{*, \boxplus}_! \r \SHqxuni_{\exp, *}(- \x \A^1)^{*, \boxplus}_!$ is a map of lax symmetric monoidal functors w.r.t.~$\boxplus$, i.e., we have isomorphisms:
\begin{eqnarray}
P_{\exp}(g\x\id)_!(f\x\id)^\ast & \stackrel \simeq \r& (g\x\id)_!(f\x\id)^\ast P_{\exp}\label{eq-Pexp-gf} \\
P_{\exp}(-\boxplus-) & \stackrel \simeq \r & P_{\exp} \boxplus P_{\exp} \label{eq-Pexp-boxplus}
\end{eqnarray}
Moreover, $P_{\exp}(\id \x 0)_* \un \simeq (\id \x u)_! \un[1]$, i.e., it preserves the monoidal units (with respect to the additive convolution) in $\SH(X \x \A^1)$ and $\SH_{\exp,*}(X \x \A^1)$.
\item \label{item-blah 2}
The inclusions $\iota$ constitute a map of \emph{non-unital} (but lax unital) symmetric monoidal functors 
$$(\SHqxuni_{\exp,*})(- \x \A^1)^{*,\boxplus}_! \stackrel \iota \hookrightarrow \SHqxuni(- \x \A^1)^{*,\boxplus}_!.$$
\end{enumerate}
\xprop

\pf
\eqref{item-blah 1}: This holds since $\im p^*$ is an ideal w.r.t. the additive convolution product. Indeed, by smooth base change in the cartesian diagram:
$$\xymatrix@C=50pt{
X\x \A^1 \x Y \x \A^1 \ar[r]^{p\x\id} \ar[d]_{\add} & X\x Y \x \A^1 \ar[d]^{\id\x p} \\
X\x Y \x \A^1 \ar[r]^{p} & X\x Y
}$$
we get an isomorphism for $F \in \SH(X)$, $G \in \SH(Y \x \A^1)$:
\begin{equation}
p^\ast F \boxplus G\simeq p^\ast(\id\x p)_\ast(F\boxtimes G).\label{eqP*Boxplus}
\end{equation}
Therefore $\boxplus$
passes to the quotient $\SH_{\exp}$ and therefore gives a convolution product on that category. 
The compatibility of $\boxplus$ with *-pullbacks and !-pushforwards is \Cref{prop-SHquni ring structure}.

\eqref{item-blah 2}: 
For context, recall from \cite[Lemma~2.23, Remark~2.24]{CassHoveScholbach:Exponential} that $\SH_{\exp,*}$ is generally stable only under the functors $(f\x\Id)_\ast,(f\x\Id)^!$. On the intersection with $\SHqxuni(-\x\A^1)$, the situation is better: by \Cref{lem0p}, 
$$\ker(0^\ast)=\ker(p_\ast)\subset \SHqxuni(-\x\A^1),$$
so for any $f$, $(f\x\Id)^\ast,(f\x\Id)_!$ preserve it.\medskip

This shows that $\SH_{\exp}(-\x\A^1)^*_!$ is a functor on $\Corr(\St)$.
Again using \Cref{lem0p}, we get in $\SHqxuni(-\x\A^1)$ the commutative diagram:
\[\begin{tikzcd}
p_\ast\add_\ast (-\boxtimes-)\arrow[r,"\simeq"] & (p\x p)_\ast(-\boxtimes-)\arrow[d,"\simeq"] & p_\ast\boxtimes p_\ast\arrow[d,"\simeq"] \arrow[l] \\
& (0\x 0)^\ast(-\boxtimes-)\arrow[r,"\simeq"] & 0^\ast\boxtimes 0^\ast
\end{tikzcd}\]
hence $\boxplus$ preserves $\ker(p_\ast)$ inside $\SHqxuni(-\x\A^1)$.
This allows us to define $\SHqxuni_{\exp, *}(-\x\A^1)^{\ast,\boxplus}_!$ to be the full subfunctor of $\SH(-\x\A^1)^{\ast,\boxplus}_!$ with value $\ker(p_\ast)$. 

The monoidal units for $\boxplus$ are \emph{not} preserved under $\iota$: they are $u_! \un[1]$ in the $\SH_{\exp,*}$ subcategory, but $0_* \un$ in $\SHqxuni(X \x \A^1)$. However, the boundary map $0_* \un \r u_! \un[1]$ is an isomorphism in the quotient category $\SH_{\exp}$.
\xpf

\section{Verdier specialization and monodromic nearby cycles}

Throughout this section, we consider the following setup, where $X \in \St$ and the squares are cartesian:
\begin{equation}
\xymatrix{
        X_\eta \ar[r]^j \ar[d]^{f_\eta} & X \ar[d]^f & X_s \ar[l]_i \ar[d]^{f_s} \\
        \Gm \ar[r]^u \ar[dr]_q & \A^1 \ar[d]^p & S \ar[l]_0 \\
        & S.
}
\label{eqn-notation X over A1 etc}
\end{equation}
We write $\Gamma_f : X \r X \x \A^1$ for the graph of $f$. Here and below, $- \x - $ denotes the fiber product over our base scheme $S$.

\subsection{Definitions and first properties}

\defi
\label{defi-specialization}
The \emph{(quasi-)unipotent Verdier specialization} is the functor
$$\Spqxuni := \Spqxuni_f : \SH(X) \stackrel{\Gamma_{f?}} \r \SHqxuni(X \x \A^1) \stackrel{(i \x \id)^*} \r \SHqxuni(X_s \x \A^1).$$
Here $\Gamma_{f?}$ is the right adjoint of the functor
\begin{equation}
\SHqxuni(X \x \A^1) \subset \SH(X \x \A^1) \stackrel{\Gamma_f^*} \r \SH(X).
\label{eqn-action}
\end{equation}
(To simplify the notation we suppress the specification of unipotent / quasi-unipotent in the functor $\Gamma_{f?}$.)
\xdefi

\rema
\label{rema-explain Gamma ?}
The functor $\Gamma_f^* : \SHqxuni(X \x \A^1) \r \SH(X)$ is the value of $\SHqxuni$ on the map $(X, 1) \stackrel{(\Gamma_f, 1)} \r (X \x \A^1, \Gm)$.
Therefore $\Gamma_{f?}$ is the value of $\SHqxuni$ after passing to right adjoints, as explained in \Cref{rema-right adjoints}.

For the étale theory, \Cref{Lem-Kun} implies that, over a locally étale finite base scheme $S$, $\Spqxuni$ can be equivalently rewritten as 
$$\Spqxuni : \SH_\et(X) \stackrel{\Gamma_{f?}} \r \SH_\et(X) \t_{\SH_\et(S)} \SHqxuni_\et(\A^1) \stackrel{i^* \t \id} \r \SH_\et(X_s) \t_{\SH_\et(S)} \SHqxuni_\et(\A^1),$$
where the first functor is the right adjoint of the functor
\begin{equation}
\SH_\et(X) \t_{\SH_\et(S)} \SHqxuni_\et(\A^1) \r \SH_\et(X) \t_{\SH_\et(S)} \SH_\et(\A^1) \stackrel{\act} \r \SH_\et(X),
\nonumber
\end{equation}
where in turn $\act := \Gamma_f^* \circ (- \boxtimes -) \simeq - \otimes f^* -$ is the natural action of $\SH_\et(\A^1)$ on $\SH_\et(X)$.
For this reason, we refer to the functor in \eqref{eqn-action} also as the action functor below.
A similar description holds for $\Spuni$ for $\SH$ (but not for $\Spquni$).
\xrema

\rema
As the name suggests, $\Spqxuni$ is a specialization system in the sense of Definition \ref{defSpec} (over $\A^1 = \A^1 \stackrel 0 \gets S$).
Indeed, the action functors assemble to a map of lax symmetric monoidal functors
$\Corr(\St_{\A^1_S}) \r \PrL$.
The right adjoints $\Gamma_{-?}$ are therefore lax compatible with *-pullbacks and !-pushforwards by Lemma \ref{LemAdj}. On the level of individual morphisms, this means that for $X \stackrel h \r Y \stackrel g \r \A^1$ there is a natural transformation
$$\xymatrix{
    \SH(Y) \ar[r]^(.4){\Gamma_{g?}} \ar[d]^{h^*} & 
    \SHqxuni(Y \x \A^1) \ar[d]^{(h \x \id)^*} \\
    \SH(X) \ar[r]_(.4){\Gamma_{(gh)?}} \ar@{=>}[ur] & 
    \SHqxuni(X \x \A^1).
}$$
If $h$ is smooth, then this natural transformation is an isomorphism since the left adjoints, i.e., $(h (\x \id))_\sharp$, commute with the action functors by smooth base change.
Similarly, for proper $h$, $h_!$ commutes with $\Spqxuni$.
\xrema

The above definition admits the following variant.
\defi
\label{defi-monodromic nearby cycles}
\label{defi-non-monodromic nearby cycles}
We define the \emph{monodromic (quasi-)unipotent nearby cycles functor} to be the composite
$$\Psiqxuni : \SH(X_\eta) \stackrel{\Gamma_{f_\eta?}} \r \SHqxuni(X_\eta \x \Gm) \stackrel{(i \x \id)^* (j \x \id)_*} \r  \SHqxuni(X_s \x \Gm),$$
where $\Gamma_{f_\eta?}$ is again the right adjoint of the natural action functor (restricted to (quasi-)unipotent objects on $\Gm$).
We will also consider the (non-monodromic) \emph{(quasi-)unipotent nearby cycles functor}
$$\psiqxuni_f:=1^\ast \Psiqxuni_f : \SH(X_\eta) \r \SH(X_s).$$
\xdefi

Both $\Psiqxuni$ and $\psiqxuni$ are specialization systems (over $\Gm \subset \A^1 \stackrel 0 \gets S$).
Up to replacing $\DM$ by $\SH$, $\Psiuni$ is precisely what was considered in \cite[Definition~3.1]{Cass2024CentralMO}, and $\psiuni$ (see there) is equivalent to Ayoub's unipotent nearby cycles functor. We will identify $\Psiquni$ with Ayoub's tamely ramified nearby cycles functor in \Cref{coro-comparison Ayoub} below.

The following result describes the special (co)fiber of the Verdier specialization system, and its trivial effect on objects supported on $X_s$.
Both the following isomorphisms and the ones in \Cref{coro-Spqxuni open} below can be upgraded to isomorphisms of lax symmetric monoidal lax natural transformations, which we leave to the reader.

\begin{prop}
    With the geometric setup as in \eqref{eqn-notation X over A1 etc}, 
    there are natural isomorphisms:
    \begin{eqnarray}
    \Spqxuni i_\ast& \simeq & 0_\ast:\SH(\mX_s)\to \SHqxuni(\mX_s \x \A^1)
    \label{eqn-Sp i_* = 0_*}
    \\
    p_\ast \Spqxuni & \simeq & 0^\ast \Spqxuni   \simeq i^\ast :\SH(\mX)\to \SH(\mX_s)
    \label{eqn-p_* Sp = 0^* Sp = i^*}
    \\
    i^!& \simeq & 0^!\Spqxuni  \simeq  p_! \Spqxuni :\SH(\mX)\to \SH(\mX_s)\label{eq0Sp}
    \label{eqn-i^! = 0^! Sp = p_! Sp}
    \end{eqnarray}
\end{prop}

\begin{proof}
Consider the following commutative diagram with cartesian squares:
    \begin{equation}
    \begin{tikzcd}
        \mX_s\arrow[r,"i"]\arrow[d,"i"] & \mX\arrow[d,"0"] & \mX_s\arrow[l,swap,"i"]\arrow[d,"0"]\\
        \mX\arrow[r,"\Gamma_f"]\arrow[dr,equal] & X \x \A^1 \arrow[d,"p"] & X_s \x \A^1 \arrow[l,swap,"i \x \id"]\arrow[d,"p"]\\
        & \mX & \mX_s\arrow[l,swap,"i"]
    \end{tikzcd}
    \label{eqn-some diagram}
    \end{equation}
    The isomorphism \eqref{eqn-Sp i_* = 0_*} is the following:
    \begin{align}
        \Spqxuni_f i_\ast:=(i \x \id)^\ast (\Gamma_f)_? i_\ast\simeq (i \x \id)^\ast 0_\ast i_\ast\simeq 0_\ast  i^\ast i_\ast \simeq 0_\ast \nonumber
    \end{align}
    where the second isomorphism is by proper base change and the first one is obtained by passing to right adjoints in the commutative square:
    \[\begin{tikzcd}
        \SH(\mX_s) & \SH(\mX)\arrow[l,swap,"i^\ast"]\\
        \SH(\mX)\arrow[u,swap,"i^\ast"] & \SHqxuni(X \x \A^1).\arrow[u,swap,"0^\ast"]\arrow[l,swap,"(\Gamma_f)^\ast"]
    \end{tikzcd}\]

    In order to establish \eqref{eqn-p_* Sp = 0^* Sp = i^*}, we consider the following diagram whose middle and right vertical maps arise from the previous diagram by passing to horizontal right adjoints:
    \[\begin{tikzcd}
        p_\ast (\Gamma_f)_?\arrow[r,"\simeq"]\arrow[ddr] & p_\ast0_\ast 0^\ast(\Gamma_f)_?\arrow[d]\arrow[r,"\simeq"] & 0^\ast(\Gamma_f)_?\arrow[d]\\
        \Id\arrow[u,swap,"\simeq"]\arrow[ddr] &  p_\ast 0_\ast i_\ast i^\ast\arrow[r,"\simeq"] & i_\ast i^\ast\\
        & p_\ast (\Gamma_f)_? i_\ast i^\ast\arrow[u,swap,"\simeq"] & \\
        & i_\ast i^\ast\arrow[u,swap,"\simeq"]\arrow[uur,equal]
    \end{tikzcd}\]
    where the upward vertical equivalences come from passing to the right adjoint, the left triangle commutes by adjunction, the right triangle commutes by compatibility of adjunction with the composition $p\circ 0\simeq \Id$, the two other squares trivially commute, and the upper left horizontal arrow is an isomorphism by \Cref{lem0p}. We then obtain that the following diagram is commutative:
    \[\begin{tikzcd}
        p_\ast ((i \x \id_{\A^1})^\ast) (\Gamma_f)_?
        \arrow[d,"\simeq"] & i^\ast p_\ast(\Gamma_f)_?\arrow[l,swap] \arrow[r,"\simeq"]\arrow[d,"\simeq"] & i^\ast \arrow[d,"\simeq"]\\
        0^\ast ((i \x \id_{\A^1})^\ast) (\Gamma_f)_?\arrow[r,"\simeq"] & i^\ast 0^\ast(\Gamma_f)_?\arrow[r] & i^\ast i_\ast i^\ast.
    \end{tikzcd}\]
    Hence each map is an isomorphism, confirming \eqref{eqn-p_* Sp = 0^* Sp = i^*}.
    By a dual argument, the following diagram is commutative, which gives the claim in \eqref{eqn-i^! = 0^! Sp = p_! Sp}:
    \[\begin{tikzcd}
        p_! (i \x \id_{\A^1})^\ast (\Gamma_f)_? & i^\ast p_!(\Gamma_f)_?\arrow[l,swap,"\simeq"] & i^!\arrow[l,swap]\\
        0^!(i \x \id_{\A^1})^\ast (\Gamma_f)_?\arrow[u,swap,"\simeq"] & i^\ast 0^!(\Gamma_f)_?\arrow[u,swap,"\simeq"]\arrow[l,swap] & i^\ast i_\ast i^!. \arrow[l,swap,"\simeq"]\arrow[u,swap,"\simeq"]
    \end{tikzcd}\]
\end{proof}

The following computation in \eqref{eqn-u^* Sp = Psi j^*} expresses a close interplay of the specialization functor $\Spqxuni$ and the nearby cycles functor $\Psiqxuni$: the (quasi-)unipotent nearby cycles functor $\Psiqxuni$ is completely determined by the value of $\Spqxuni$ (on objects coming from the open locus $X_\eta$).
Conversely, by \eqref{eqn-u^* Sp j_* = Psi}, nearby cycles are determined by $\Spqxuni$.

\coro
\label{coro-Spqxuni open}
Again using the notation from \eqref{eqn-notation X over A1 etc}, we have the following isomorphisms
\begin{eqnarray}
    u^\ast \Spqxuni & \simeq & \Psiqxuni j^\ast,
    \label{eqSpPsi}
    \label{eqn-u^* Sp = Psi j^*}
    \\
    u^* \Spqxuni j_* & \simeq & \Psiqxuni, 
    \label{eqn-u^* Sp j_* = Psi}\\
    \Spqxuni j_\ast& \simeq & u_\ast\Psiqxuni 
    \label{eqn-Sp j_* = u_* Psi} 
    \\
    u_!\Psiqxuni & \simeq & \Spqxuni j_!,
    \label{eqn-u_! Psi = Sp j_!}
    \\
    i^\ast j_\ast& \simeq & q_\ast \Psiqxuni.
    \label{eqQPsi}
    \label{eqn-i^* j_* = q_* Psi}
\end{eqnarray}
\xcoro

\pf
    
    The following cartesian diagram
    \[\begin{tikzcd}
\mX_\eta\arrow[r,"(j \x \id) \circ\Gamma_{f_\eta}"]\arrow[d,"j"] & X \x \Gm \arrow[d,"u"] & X_s \x \Gm \arrow[l,swap,"i \x \id"]\arrow[d,"u"]\\
        \mX\arrow[r,"\Gamma_f"] & X \x \A^1 & X_s \x \A^1 \arrow[l,swap,"i \x \id"]
    \end{tikzcd}\]
    gives by base change our claim in \eqref{eqn-u^* Sp = Psi j^*}:
    \begin{align}\label{IsomSpju}
     u^\ast \Spqxuni&:=u^\ast (i \x \id_{\A^1})^\ast (\Gamma_f)_?\simeq (i \x \id_{\Gm})^\ast u^\ast (\Gamma_f)_?\nn\\
     &\simeq (i \x \id_{\Gm})^\ast (j \x \id_{\Gm})_\ast(\Gamma_{f_\eta})^{\qxuni}_? j^\ast=:\Psiqxuni j^\ast
    \end{align}
    where the second isomorphism is obtained by passing to right adjoints in the commutative diagram:
    \[\begin{tikzcd}
        \SH(\mX_\eta)\arrow[d,"j_!"] & & \SHqxuni(X \x \Gm)\arrow[ll,swap,"((j \x \id) \circ\Gamma_{f_\eta})^\ast"]\arrow[d,"u_!"]\\
        \SH(\mX) & & \SHqxuni(X \x \A^1)\arrow[ll,swap,"(\Gamma_f)^\ast"]
    \end{tikzcd}\]
    The isomorphism \eqref{eqn-u^* Sp j_* = Psi} is an immediate consequence.
    To prove \eqref{eqn-Sp j_* = u_* Psi}, we consider the following commutative diagram, whose horizontal rows are localization cofiber sequences and where $\alpha$ is obtained from \eqref{eqn-u^* Sp = Psi j^*} by adjunction:
    \[\begin{tikzcd}
        u_! u^\ast \Spqxuni\arrow[r]\arrow[d,"\simeq \text{\eqref{eqn-u^* Sp = Psi j^*}}"] &  \Spqxuni\arrow[dd,equal]\arrow[r] & 0_\ast 0^\ast \Spqxuni\arrow[d,"\simeq \text{\eqref{eqn-p_* Sp = 0^* Sp = i^*}}"]
        \\
        u_! \Psiqxuni j^\ast\arrow[d,"\alpha"] & & 0_\ast i^\ast\arrow[d,"\simeq \text{\eqref{eqn-Sp i_* = 0_*}}"]
        \\
        \Spqxuni j_! j^\ast\arrow[r] & \Spqxuni\arrow[r] & \Spqxuni i_\ast i^\ast.
    \end{tikzcd}\]
    Hence $\alpha$ is an isomorphism, which
    implies \eqref{eqn-u_! Psi = Sp j_!}.
    A similar argument shows that the map $\Spqxuni j_\ast\to u_\ast \Psiqxuni$ is an isomorphism too, confirming \eqref{eqn-Sp j_* = u_* Psi}.
    Finally, \eqref{eqn-i^* j_* = q_* Psi} then follows from this combined with \eqref{eqn-p_* Sp = 0^* Sp = i^*}.
\xpf

\rema\label{remqij}
    By stacking the two diagrams used to define \eqref{eqn-Sp j_* = u_* Psi} and \eqref{eqn-p_* Sp = 0^* Sp = i^*}, we get that the isomorphism \eqref{eqn-i^* j_* = q_* Psi} is obtained by adjunction from the following commutative diagram with a cartesian square:
    \[\begin{tikzcd}[sep=large]
\mX_\eta\arrow[r,"(j \x \id) \circ\Gamma_{f_\eta}"]\arrow[dr,"j"] & X \x \Gm \arrow[d,"q"] & X_s \x \Gm \arrow[l,swap,"i \x \id"]\arrow[d,"q"]\\
& \mX & \mX_s\arrow[l,swap,"i"]
    \end{tikzcd}\]
    The isomorphism \eqref{eqn-i^* j_* = q_* Psi} was not a priori obvious. It is an analogue of \cite[Proposition 3.2.37]{ayoub2022anabelian}, where we avoid the use of étale descent by using the right definition of quasi-unipotent objects in the Nisnevich setting (see \cite[Remark 3.2.9]{ayoub2022anabelian}).
\xrema

\subsection{Computations}

In addition to the compatibility of $\Spqxuni$ with proper pushforward and smooth pullback (encoded in the notion of a specialization system), there is one more key computational fact about the specialization functor, namely a computation in the presence of a contracting action of the multiplicative monoid $\A^1$.
We discuss this result and show a few concrete examples which are going to be key for the proof of the Thom--Sebastiani theorem.

The following statement is similar in spirit to \cite[Theorem~1.2]{ivorra2023nearby}.
We will apply it below only in the case of the constant sheaf $\un \in \SH(X)$.
In this special case the point of the statement is that one may compute $\Spquni_f \un$ by \emph{choosing} (where possible) an action of the multiplicative monoid $\A^1$ of a convenient degree. \Cref{exam-product of two standards} below illustrates this point.
Recall from \eqref{eqn-maps Fix} the notation pertaining to fixed points of an $\A^1$-action.

\propp
\label{prop-compute Sp in contracting situation}
Consider the following situation:
$$\xymatrix{
    \Fix(X) \ar[r]_(.6)v & X_s \ar[r]_i \ar[d]^{f_s} & X \ar[d]^f \ar@/_1pc/[ll]_p \\
    & S \ar[r]^0 & \A^1
}$$
The map $f$ is supposed to be equivariant with respect to an admissible action of the multiplicative monoid $\A^1$, where the action on the base $\A^1$ is by weight $d > 0$.
We suppose $d \in \calO(S)^\x$ in the quasi-unipotent case and $d = 1$ in the unipotent case.

Let $h := (p, f) : X \r \Fix(X) \x \A^1$ (which is $\A^1$-equivariant for weights $(0,d)$ on the target).
Then there is a functorial isomorphism (where $\SHqxuni(X)$ refers to the induced action of $\Gm \subset \A^1$ on $X$):
$$v^* \Spqxuni_f \simeq h_* : \SHqxuni(X) \r \SHqxuni(\Fix(X) \x \A^1).$$
\xprop

\pf
Put $W := X \x \A^1$.
We refer to the $\Gm$-action on $W$ given by $\lambda \cdot (x, t) := (\lambda^n \cdot x, \lambda^m t)$ as the $(n, m)$-action.
We denote by $\SHXqxuni{(n,m)}(X \x \A^1)$ the (quasi-)unipotent full subcategory for that action.

Fix $M \in \SHqxuni(X)$.
Then $\Gamma_{f*} M \in \SHXqxuni{(1,d)}(W)$ since the map $\Gamma_f : X \r X \x \A^1$ is $(1, d)$-equivariant.

Let $\Pi^{(0,1)}$ be the right adjoint of the inclusion $\SHXqxuni{(0,1)}(W) \subset \SH(W)$.
By smooth base change it restricts to a functor $\Pi^{(0,1)} : \SHXqxuni{(1,d)}(W) \r \SHXqxuni{(1,d)}(W) \cap \SHXqxuni{(0,1)}(W)$.
By \Cref{lem2TorusAct}, $\Gamma_{f?} M = \Pi^{(0,1)} \Gamma_{f*} M$ is quasi-unipotent with respect to the action of the group $\Gm \x \Gm$ whose first copy acts by weight $(1,d)$ and the second one by weight $(0,1)$.
In particular, it is quasi-unipotent for the weight $(1,0)$ $\Gm$-action, by restriction along the embedding $\Gm \subset \Gm \x \Gm$, $\lambda \mapsto (\lambda, \lambda^{-d})$. 

The $(1,0)$-$\Gm$-action is the original one on $X$ and the trivial action on $\A^1$.
It therefore extends to an $\A^1$-action, whose fixed points are $\Fix(X) \x \A^1$.
By Lemma \ref{lem0p}, we have $(p \x \id_{\A^1})_* F \simeq ((i \circ v)  \x \id_{\A^1})^* F$ for any $F \in \SHXqxuni{(1,0)}(W)$.

In particular, $v^* \Spqxuni_f M \simeq ((i \circ v) \x \id)^* \Pi^{(0,1)} \Gamma_{f*} M \simeq (p \x \id)_* \Pi^{(0,1)} \Gamma_{f*} M$.
The map $p$ is in particular $(0,1)$-equivariant, so that the last expression reads $\Pi p_* \Gamma_{f*} M$ where $\Pi$ is the right adjoint to $\SHqxuni (\Fix(X) \x \A^1) \subset \SH(\Fix(X) \x \A^1)$ (for the weight 1-action).
This is equal to $\Pi h_* M$.
Now $h_* M \in \SHXqxuni{(0,d)}(\Fix(X) \x \A^1)$ which is equal (by \Cref{exam-quasi-unipotent insensitive to powers}) to $\SHXqxuni{(0,1)}(\Fix(X) \x \A^1)$. Therefore $\Pi h_* M \simeq h_* M$, which implies the asserted isomorphism $v^* \Spqxuni_f M \simeq h_* M$.
\xpf

\exam
\label{exam-one key computation}
Let $X = \A^1 \x \Gm \stackrel{f} \r \A^1$, for $f := e_d^m: (x, t) \mapsto x^d t^m$. We assume $d \in \calO(S)^\x$.
For the $\A^1$-action on $X$ of weight 1 on $\A^1$ and trivial on $\Gm$, we have $\Fix(X) = \Gm$, $p = \pr_2$ and the map $v$ is a nil-thickening.
Hence \Cref{prop-compute Sp in contracting situation} gives
$$\Spquni_f \un \simeq v_* h_* \un.$$
We can postcompose this with $1^*$ (in the $\A^1$-direction) and reproduce the computation of Ayoub in \cite[Proposition~3.5.12]{Ayoub2018LesSOII}.

If $m = d = 1$, we get $\Spqxuni_f \un \simeq h_* \un \simeq \un_{\Gm \x \A^1}$.

A similar computation can be done for $X = \A^1 \r \A^1$ with $f = e_d : x \mapsto x^d$.
\xexam

\exam
\label{exam-product of two standards}
Suppose that $\N \cap \calO(S)^\x \ne \{1\}$.
We now consider two copies of \Cref{exam-one key computation}.
I.e., for $r = 1, 2$, $X_r = \A^1 \x \Gm \stackrel{f_r} \r \A^1$, with $f_r = e_{d_r}^{m_r}$ and $d_1, d_2 \in \N \cap \calO(S)^\x$.
Let 
$$f := f_1 \cdot f_2 : X_1 \x X_2 \r \A^1$$
be the product of these two functions.

We can choose $a, b \ge 1$ such that $d := ad_1 + bd_2 \in \calO(S)^\x$, namely $a := d_2(r-1)$ and $b := d_1$, where $r > 1$, $r \in \N \cap \calO(S)^\x$.
If we let $\A^1$ act on $X := X_1 \x X_2$ by weight $(a, b)$ on the two factors $\A^1$ and trivially on the two copies of $\Gm$, and by weight $d$ on $\A^1$, then the map $f := f_1 \cdot f_2$ is $\A^1$-equivariant. 
The fixed locus is $\Fix(X) = \Gm^2$.
(In contrast to \Cref{exam-one key computation}, the inclusion $\Fix X \stackrel v \r X_s$ has codimension 1 in this example.)
The map $h = (p, f_1 \cdot f_2)$ arising in \Cref{prop-compute Sp in contracting situation} is
$$\A^2 \x \Gm^2 \stackrel{(p_1, f_1) \x (p_2, f_2)} \r \Gm^2 \x \A^2 \stackrel{\id \x \mult} \r \Gm^2 \x \A^1.$$
We can therefore apply \Cref{prop-compute Sp in contracting situation} to $f_1$, to $f_2$ and also to $f_1 \cdot f_2$.
We obtain a chain of isomorphisms
\begin{eqnarray*}
    \Spquni_{f_1 \cdot f_2}(\un)|_{\Gm^2} & \simeq & \mult_* ((p_1, f_1) \x (p_2, f_2))_* (\un_{X_1} \boxtimes \un_{X_2}) \\
    &\simeq &\mult_* ((p_1, f_1)_* \un \boxtimes (p_2, f_2)_* \un)  \\
    &\simeq &\mult_* (\Spquni_{f_1} \un \boxtimes \Spquni_{f_2} \un) \\
    &=:&\Spquni_{f_1} \un \boxdot \Spquni_{f_2} \un.
\end{eqnarray*}
We have used that $(p_r, f_r)$ is finite (in order to commute !-pushforwards with $\boxtimes$) and in the last isomorphism we have suppressed the pullback along the nil-thickenings $\Fix(X_r) \subset f_r^{-1}(0)$ from the notation.
\xexam

\exam
\label{exam-sum of two standards}
We again consider two copies of \Cref{exam-one key computation} as before, but now consider the sum
$$f := f_1 + f_2 : X_1 \x X_2 \r \A^1$$
of these two functions.
In this case \Cref{prop-compute Sp in contracting situation} gives an isomorphism
$$\Spquni_{f_1 + f_2}(\un) |_{\Gm^2} \simeq \add_* (\Spquni_{f_1} \un \boxtimes \Spquni_{f_2} \un) = \Spquni_{f_1} \un \boxplus \Spquni_{f_2} \un.$$
Indeed, the only change in the above argument is the choice of degrees: we let $\A^1$ act on $X_1 \x X_2$ by weights $(d_2, d_1)$ on the two $\A^1$-factors and trivially on the two $\Gm$-factors.
Then $f$ is $\A^1$-equivariant for the weight $d$-action, for $d := d_1 d_2 \in \calO(S)^\x$. If $d_1=d_2=1$, the above also holds for $\Spuni$.
\xexam

We will now see another consequence of \Cref{prop-compute Sp in contracting situation}, namely the computation of the specialization functor in the case of a trivial family.

\defi
\label{defi-cospecialization}
    The \emph{cospecialization morphism} 
    \begin{align}
         \cospec : p^\ast i^\ast &\to \Spqxuni_f:\SH(\mX)\to \SHqxuni(X_s \x \A^1) \nonumber
    \end{align}
    is the map (between functors $\SH(X) \r \SHqxuni(X_s \x \A^1)$)
    \begin{align}
        p^\ast i^\ast\simeq (i \x \id_{\A^1})^\ast p^\ast\to (i \x \id_{\A^1})^\ast(\Gamma_f)_?=:\Spqxuni_f \nonumber
    \end{align}
    obtained from the adjunction $p^\ast :\SH(\mX)\rightleftharpoons \SHqxuni(X \x \A^1):p_\ast$ resulting from the bottom part of \eqref{eqn-some diagram}.
\xdefi

\coro\label{corr-SpConst}
    For an arbitrary $Y/S$, consider the projection maps
    $Y\stackrel{\pr_1} \gets X := Y \x \A^1 \stackrel {\pr_2} \r \A^1$.
    The cospecialization gives an isomorphism 
    (between functors $\SH(Y)\to \SHqxuni(Y \x \A^1)$):
         $$\pr_1^\ast \simeq \Spqxuni_{\pr_2} \pr_1^\ast.$$
\xcoro

\pf
This follows from \Cref{prop-compute Sp in contracting situation} (applied with $d=1$): in the notation there we have $\Fix(X) = Y$, $h = \id_X: X \r Y \x \A^1$.
\xpf

\subsection{Comparison with Ayoub's definition}

In this section, we relate our quasi-unipotent nearby cycles functor $\psiqxuni_f$ to the tame nearby cycles functors introduced by Ayoub.
Recall from \Cref{defi-Pi quni} the colocalization (i.e., adjunction with fully faithful left adjoint)
$$\iota : \SHXqxuni{\Gm}(X \x \A^1) \rightleftharpoons \SH(X \x \A^1) : \Piqxuni.$$

\begin{lem}\label{lemColimPi}
There is an isomorphism (where in the colimit $\N \cap \calO(S)^\x$ is
ordered by divisibility):
 \begin{align}
     \colim_{n\in \N \cap \calO(S)^\x} 1^\ast\Piuni(e_n)^\ast  \stackrel \simeq \r 1^\ast\Piquni \nonumber
 \end{align}
 \end{lem}

\begin{proof}
In the proof, we drop $X$ from the notation.
We may replace (quasi-unipotent motives on) $\A^1$ by (those on) $\Gm$, using the isomorphism 
    \begin{align}\label{eqPiGmA1}
        u^\ast \Piqxuni_{\A^1}\simeq \Piqxuni_{\Gm}u^\ast
    \end{align}
    For $n \in \N \cap \calO(S)^\x$, the map $e_n : \Gm \r \Gm (:=\GmX S)$ is étale and $\Gm$-equivariant (with respect to the usual action on the source, and the weight $n$-action on the target).
    By \Cref{exam-quasi-unipotent insensitive to powers} the categories of quasi-unipotent motives on $\Gm$ are insensitive to replacing weight 1 by weight $n$.
    By \Cref{prop-functoriality SH quni}, we have an adjunction
     \begin{align}
         (e_n)_!: \SHquni(\Gm)\rightleftharpoons \SHquni(\Gm):(e_n)^! \simeq (e_n)^\ast \nonumber
     \end{align}
     In fact, there is a slightly finer statement.
     As in the proof of \Cref{Lem-Kun}, denote by $\SH^{n-\uni}(\Gm)$ the cocomplete stable subcategory of $\SH(\Gm)$ generated by the image of $(q_n)^\ast$.
     Then there is an adjunction
     \begin{align}
         (e_n)_!: \SH^\uni(\Gm)\rightleftharpoons \SH^{n-\uni}(\Gm):(e_n)^! \simeq (e_n)^\ast \label{eqn-adjunction refined}
     \end{align}
     This follows from base change for the cartesian square
     $$\xymatrix{
        \Gm \ar[d]^q \ar[r]^{e_n} & \Gm \ar[d]^{q_n} \\
        S = \Gm/\Gm \ar[r] & \Gm /_n \Gm.
     }$$

     As $q_n$ factors through $q_{mn}$, one gets inclusions $\SH^{n-\uni}(\Gm)\subset \SH^{mn-\uni}(\Gm)$, and by definition we have
     \begin{align}
         \SHquni(\Gm)=\colim_{n}\SH^{n-\uni}(\Gm). \nonumber
     \end{align}
     The colimit is taken in $\PrLStomega$ by Lemma \ref{lemm-SHqxuni compactly generated}. (It may be computed after applying the forgetful functor to $\PrL$, but \emph{not} to $\Cat_\infty$.)
     Using \Cref{lemm-colimit right adjoints}, the continuity of $1^*$ and the adjunction \eqref{eqn-adjunction refined} (and passing to right adjoints) we have isomorphisms
     $$1^* \Piquni \simeq \colim_n 1^* \Pi^{n-\uni} \simeq \colim 1^* e_n^* \Pi^{n-\uni} \simeq \colim 1^* \Piuni e_n^*,$$ 
     where $\Pi^{n-\uni}$ is the right adjoint of the inclusion
     $\SH^{n-\uni}(\Gm) \subset \SH(\Gm)$.
 \end{proof}

\lemm
\label{lemm-colimit right adjoints}
Let $D$ be a presentable stable \ii-category and $\iota_n : C_n \subset D$ a family of fully faithful inclusions within $\PrLSt$, where $n$ runs over a filtered category $N$.
We assume that the right adjoint $\Pi_n$ of $\iota_n$ preserves colimits as well. 
Let $\iota_\infty : C := \colim_{\PrL} C_n \r D$ be the (fully faithful) colimit of these inclusions and $\Pi_\infty$ its right adjoint.
Then we have a natural isomorphism
$$\colim_n \Pi_n \stackrel \simeq \r \Pi_\infty.$$
\xlemm

\pf
In the terminology of \cite[§1]{Efimov:K-Theory}, $\iota_n$ is a map in $\Pr^{\L\L}_\St$, so the result holds by Proposition~2.67 there.
\xpf

\begin{lem}\label{lemEquiv}
    For any $n\in \N \cap \calO(S)^\x$, and $f:\mX\to\A^1$, consider the following diagram with cartesian squares:
    \[\begin{tikzcd}[sep=small]
        & X_{n,\eta}\arrow[dl,swap,"e_n"]\arrow[rr]\arrow[dd] & & X_n\arrow[dl,swap,"e_n"]\arrow[dd,pos={0.3},"f_n"] & & X_{n,s}\arrow[ll]\arrow[dl,swap,"\iota_n"]\arrow[dd]\\
        X_\eta\arrow[rr]\arrow[dd] && X\arrow[dd,pos={0.3},"f"] && X_s\arrow[ll]\arrow[dd]\\
        & \Gm\arrow[dl,swap,"e_n"]\arrow[rr] & & \A^1\arrow[dl,swap,"e_n"] & & 0_n\arrow[ll]\arrow[dl]\\
        \Gm\arrow[rr] && \A^1 && 0\arrow[ll]
    \end{tikzcd}\]
    where $\iota_n$ is, up to nil-thickenings, an isomorphism.
    We have the following isomorphism of specialization systems:
    \begin{align}
        \psiquni_f & \simeq \colim_{n\in\bN \cap \calO(S)^\x}(\iota_n)_\ast \psiuni_{f_n}(e_n)^\ast \label{eqn-Sp 1^* quni vs uni}
    \end{align}
\end{lem}

\begin{proof}
    Notice that $\psiqxuni$ can be rewritten as:
    $$\psiqxuni:=(i\x 1)^\ast\Pi^\qxuni((j\times \Id)\circ\Gamma_{f_\eta})_\ast$$
We consider the following commutative diagram with cartesian squares:
   \[\begin{tikzcd}[sep=large]
& X_n \x \Gm \arrow[d,"e_n\x\Id"]&\\
X_{n,\eta} \arrow[r,"e_n \x f_{n,\eta}"]\arrow[d,"e_n"] \arrow[ur,"(j\times \Id)\circ \Gamma_{f_{n,\eta}}"]&
X \x \Gm \arrow[d,"\Id\x e_n"] & 
X_{n,s} \arrow[ul,swap,"i \x 1"]\arrow[d,"\iota_n"]\\
X_\eta\arrow[r,"(j\x\Id)\circ\Gamma_{f_\eta}"] & 
X \x \Gm & 
X_s. \arrow[l,swap,"i \x 1"]\arrow[ul,swap,"i\x 1"]\\
    \end{tikzcd}\] 
We then get:
\begin{align}
\colim_{n}(\iota_n)_\ast \psiuni_{f_n}(e_n)^\ast&:=\colim_{n}(\iota_n)_\ast (i\x 1)^\ast\Pi^\uni((j\times \Id)\circ \Gamma_{f_{n,\eta}})_\ast (e_n)^\ast\nn\\
&\simeq \colim_{n}(i\x 1)^\ast\Pi^\uni (e_n\x f_{n,\eta})_\ast (e_n)^\ast\nn\\
&\simeq \colim_{n}(i\x 1)^\ast\Pi^\uni (e_n)^\ast ((j\x\Id)\circ\Gamma_{f_\eta})_\ast\nn\\
&\simeq (i\x 1)^\ast\Pi^\quni ((j\x\Id)\circ\Gamma_{f_\eta})_\ast\nn\\
&=:\psiquni_f
\end{align}
where the second line holds by proper base change (in the top right lozenge) and since $\Piuni$ commutes with $(e_n \x \Id)_\ast$ (\Cref{rema-right adjoints}), the third by smooth base change, and the fourth by \Cref{lemColimPi}.
\end{proof}

\coro
\label{coro-comparison Ayoub}
Let $S$ be any affine base scheme.    
The (non-monodromic) quasi-unipotent nearby cycles functor $\psiquni_f:= 1^\ast \Psiquni_f$ coincides with Ayoub's (tame) nearby cycles functor from \cite[Section 3.5]{Ayoub2018LesSOII}.
\xcoro

\pf
By \cite[Proposition~3.22]{Cass2024CentralMO} (which adapts to $\SH$ rather than $\DM$), the functor $\psiuni_f:=1^\ast \Psiuni_f$ is isomorphic to Ayoub's unipotent nearby cycles functor. From \cite[Proposition~1.5.7]{preis2023motivic}, Ayoub's definition of the tame nearby cycles functor can be rewritten as $\colim_{n\in\N \cap \calO(S)^\x}(\iota_n)_\ast \psiuni_{f_n}(e_n)^\ast$
(it is proven for étale motives for $X$ defined over a strictly Henselian valuation ring in \cite[Proposition~1.5.7]{preis2023motivic}, but the purely diagrammatic proof works for $\SH$ and over $\A^1_S$), so our claim holds by \Cref{lemEquiv}.
\xpf

\subsection{Comparison with Verdier specialization}\label{Sect-Comp verd}

We now link Verdier's monodromic nearby cycles \cite[Proposition 7.1]{Verdiespecial} to our monodromic nearby cycles functor.
Recall that the non-monodromic nearby cycles functor $\psiqxuni := 1^* \Psiqxuni$ (\Cref{defi-non-monodromic nearby cycles}) is obtained by discarding the monodromy datum on $\Gm$. The following result shows that, conversely, this non-monodromic functor is able to recover the monodromy on nearby cycles.

\begin{prop}\label{propVerdMon}    
    Given a function $f:\mX\to\A^1$, 
     consider the function $f/r : X \x \Gm \r \A^1$, $(x, r) \mapsto f(x)/r$.
    Then we have a natural isomorphism between the monodromic nearby cycles for $f$ and the non-monodromic ones for $f/r$:
    \begin{eqnarray}
        \Psiqxuni_f&\simeq \psiqxuni_{f/r}q^\ast:\SH(\mX_\eta)\to \SHqxuni(X_s \x \Gm) \nonumber
    \end{eqnarray}
\end{prop}

\begin{proof}
    The multiplication map $\mult : \Gm \x \A^1 \r \A^1$ is $\Gm$-equivariant, where we let $\Gm$ act only on $\A^1$.
    With respect to these $\Gm$-actions, \Cref{prop-functoriality SH quni,rema-right adjoints} give an adjunction
    \begin{align}
        \mult_\sharp:\SHqxuni(\mX\x\Gm\x\A^1)\rightleftharpoons \SHqxuni(\mX\x\A^1):\mult^\ast \nonumber
    \end{align}
    Consider the following commutative diagram with cartesian squares and smooth vertical maps:
    \[\begin{tikzcd}[sep=large]
X\x\Gm\arrow[d,"q"]\arrow[r,"\Gamma_{f/r}"] &  \mX\x\Gm\x\A^1\arrow[d,"\Id\x \mult"] & \mX_s\x\Gm\x\A^1\arrow[l,swap,"i\x\Id"]\arrow[d,"\Id\x \mult"]\\
X\arrow[r,"\Gamma_f"] &  \mX\x\A^1 & \mX_s\x\A^1\arrow[l,swap,"i\x\Id"]
    \end{tikzcd}\]
    Base change (and relative purity for the smooth vertical maps above) then gives the isomorphism $\Spqxuni_{f/r}q^\ast\simeq \mult^\ast \Spqxuni_f$, and hence applying $u^* - j_*$ (cf.~\eqref{eqn-u^* Sp j_* = Psi}) we get the isomorphism
    \begin{equation}
    \Psiqxuni_f\simeq (\Id\x 1)^\ast \mult^\ast \Psiqxuni_f\simeq (\Id\x 1)^\ast 
        \Psiqxuni_{f/r}q^\ast =: \psiqxuni_{f/r} q^*.
    \label{eqn-some iso in some proof}
    \end{equation}
\end{proof}

We now link our definition of the specialization functor $\Spqxuni$ to Verdier's definition in \cite{Verdiespecial}, which was done using the deformation to the normal cone.
Given $f:\mX\to \A^1$, consider $D_f:=\mX[R,T]/(RT-f)$, the deformation to the normal cone of $f$. It fits into the cartesian diagram, where in the middle column all objects lie over $\A^1$ by means of the indicated functions:
\begin{equation}\label{DiagDef}
    \begin{tikzcd}
X_s \arrow[d,"i"]&         
\mX_s\x\Gm\arrow[r,"u"]\arrow[d,"i \x \id"]  \arrow[l, swap,"q"] & (\mX_s\x\A^1,\pr)\arrow[d,"R=0"] & \mX_s\x 0\arrow[l,swap,"0"]\arrow[d,"0"]\\
X & 
\mX\x\Gm\arrow[r,"T\neq 0"] \arrow[l, swap,"q"] & (D_f,T) & \mX_s\x\A^1\arrow[l,swap,"T=0"]\\
&
\mX_\eta\x\Gm\arrow[r,"j \x \id"]\arrow[u,swap,"{(j, f_\eta/r)}"] & (\mX\x\Gm,f/r)\arrow[u,swap,"R\neq 0"] & \mX_s\x\Gm\arrow[u,swap,"u"]\arrow[l, swap,"i \x \id"].
\end{tikzcd}
\end{equation}

The following is an analogue of \cite[Section 8, SP5]{Verdiespecial}:

\begin{lem}(\cite[Proposition~3.2.42]{ayoub2022anabelian})\label{LemVerdCone}
    The following natural maps are isomorphisms:
    \begin{align}
        &0^\ast \psiqxuni_{D_f} q^\ast\to \psiqxuni_{\pr}  q^\ast i^\ast \stackrel{\ref{corr-SpConst}} \simeq i^\ast.\label{cone0ast}
    \end{align}
\end{lem}

\pf
    Ayoub has proven this result in the unipotent case, or in the quasi-unipotent case in $\SH_\et$, but not in the general case due to a technical limitation that we remove here. Consider the cartesian diagram:
    \[\begin{tikzcd}
        \mX_\eta\arrow[d,"j"] & \mX_\eta\x\Gm\arrow[l,swap,"q"]\arrow[d,"j\x f_\eta/r"]\arrow[r] & \mX\x\Gm\arrow[d,"\Id\x f/r"] & \mX_s\x\Gm\arrow[l]\arrow[d,"i\x q"]\arrow[r,equal] & \mX_s\x\Gm\arrow[d," q"]\\
        \mX & \mX\x\Gm\arrow[l,swap," q"]\arrow[r] & \mX\x\A^1 & \mX\x 0\arrow[l] &\mX_s\x 0\arrow[l,swap,"i"]
    \end{tikzcd}\]
    We get from it the following morphism by base change:\begin{align}
        i^\ast j_\ast\simeq i^\ast\psiqxuni_{\pr}q^\ast j_\ast\to q_\ast\psiqxuni_{f/r}q^\ast \nonumber
    \end{align}
    (here $\psiqxuni_{\pr}$ denotes the non-monodromic (quasi-)unipotent nearby cycles functor for the projection map $\pr : X \x \A^1 \r \A^1$). In \cite[Proposition~3.2.37]{ayoub2022anabelian}, Ayoub has shown that it is an isomorphism in the unipotent case, or in the quasi-unipotent case in $\SH_\et$. 
    The following commutative diagram shows it is actually an isomorphism in $\SH$:
    \[\begin{tikzcd}
        (i \x \id)^\ast q^\ast j_\ast\simeq  q^\ast i^\ast j_\ast\arrow[d,"\simeq"]\arrow[r,"\simeq"] &  q^\ast q_\ast\Psiqxuni_f\simeq  q_\ast(\Id\x \mult)^\ast\Psiqxuni_f\arrow[d,"\simeq"]
        \\
(i \x \id)^\ast\Psiqxuni_{\pr} q^\ast j_\ast\arrow[r] &  q_\ast\Psiqxuni_{f/r} q^\ast.
    \end{tikzcd}\]
    The left vertical arrow is an isomorphism by \Cref{corr-SpConst}, the upper horizontal arrow is an isomorphism by \Cref{remqij}, and the right vertical arrow is the isomorphism appearing in \eqref{eqn-some iso in some proof}.
    Hence it is an isomorphism, which extends \cite[Proposition~3.2.37]{ayoub2022anabelian}. Then Ayoub's proof in \cite[Proposition~3.2.42]{ayoub2022anabelian} holds also in the quasi-unipotent case in $\SH$.
\xpf

Similarly to \Cref{propVerdMon}, we now prove that the monodromic specialization functor for $f$ can be recovered from the non-monodromic nearby cycles functor (for the map $T: D_f \r \A^1$).

\begin{prop}\label{PropVerdSp}
    Given $f:\mX\to \A^1$, there is a natural isomorphism
    \begin{align}
        \Spqxuni_f &\simeq \psi^\qxuni_{D_f}  q^\ast:\SH(\mX)\to \SHqxuni(X_s \x \A^1). \nonumber
    \end{align}
    Its restriction to $X_s \x \Gm$ is the one of \Cref{propVerdMon}.
\end{prop}

\begin{proof}
    Consider the map:
    \begin{align}
        \pr\x RU:D_f\x\Gm=\mX[R,T]/(RT-f)[U^{\pm 1}] & \to \mX\x\A^1\nn\\
        ((x,r,t),u) & \mapsto (x,ru). \nonumber
    \end{align}
    It fits into the commutative diagram:
    \[\begin{tikzcd}
        \mX\x\Gm=(D_f)_\eta\arrow[d," q"]\arrow[r,"\Gamma_{T_\eta}"] & D_f\x\Gm\arrow[d,"\pr\x RU"] & \mX_s\x\A^1\x\Gm\arrow[l,swap,"\tilde{i}\x\Id"]\arrow[d,"\Id\x \mult"]\\
        \mX\arrow[r,"\Gamma_f"] & \mX\x\A^1 & \mX_s\x\A^1.\arrow[l,swap,"i\x\Id"]
    \end{tikzcd}\]
    Indeed, the two compositions in the left square are:
    \[\begin{tikzcd}
       (x,t)\arrow[r]\arrow[d] &  ((x,r=f(x)/t,t),u=t)\arrow[d]\\
       x\arrow[r] & (x,f(x))
    \end{tikzcd}\]
    As $\pr\x RU$ is $\Gm$-equivariant, $(\pr \x RU)^\ast:\SHqxuni(\mX\x\A^1)\to \SHqxuni(D_f\x\Gm)$, hence we get by adjunction in the above diagram a natural counit map:
    \begin{align}\label{eqSpVerd}
        \Spqxuni_f&\simeq (\Id\x1)^\ast (\Id\x \mult)^\ast (i\x\Id)^\ast(\Gamma_f)_?\nn\\
        &\to (\Id\x1)^\ast (\tilde{i}\x\Id)^\ast(\Gamma_{T_\eta})^\qxuni_? q^\ast=:\psiqxuni_{D_f} q^\ast
    \end{align}
    The situation is more subtle here than in Proposition \ref{propVerdMon}, because the map $\pr\x RU$ is not smooth, hence one does not directly get that \eqref{eqSpVerd} is an isomorphism. 
    By localization it will be enough to show that its restriction over $\Gm$ and its restriction over $0$ are isomorphisms. By a simple diagram chase using the lower part of Diagram \eqref{DiagDef}, its restriction over $\Gm$ fits into the commutative square:
    \[\begin{tikzcd}
        u^\ast \Spqxuni_f\arrow[r]\arrow[d,"\simeq"] &  u^\ast \psiqxuni_{D_f} q^\ast\arrow[d,"\simeq"]\\
        \Psiqxuni_{f} j^\ast\arrow[r,"\simeq"] & \psiqxuni_{f/r} q^\ast j^\ast
    \end{tikzcd}\]
    where the lower isomorphism is the one of Proposition \ref{propVerdMon}, which proves the last claim and shows that the upper arrow is an isomorphism.
    By a simple diagram chase using the upper part of Diagram \eqref{DiagDef}, its restriction over $0$ fits into the commutative square:
    \[\begin{tikzcd}
        0^\ast \Spqxuni_f\arrow[r]\arrow[d,"\simeq"] &  0^\ast \psiqxuni_{D_f} q^\ast\arrow[d,"\simeq"]\\
        i^\ast\arrow[r,"\simeq"] & \psiqxuni_{\pr} q^\ast i^\ast
    \end{tikzcd}\]
    where the left vertical map is an isomorphism by \eqref{eqn-p_* Sp = 0^* Sp = i^*}, the lower horizontal map is an isomorphism by \Cref{corr-SpConst}, and the right vertical map is an isomorphism by Lemma \ref{LemVerdCone}, hence the upper horizontal map is an isomorphism.
\end{proof}

\subsection{Vanishing cycles}

\defi
Using the notation of \Cref{defi-cospecialization}, the \emph{monodromic (quasi-)unipotent vanishing cycles functor} is
$$\Phiqxuni_f := \cofib (p^* i^* \stackrel{\cospec} \r \Spqxuni_f) : \SH(X) \r \SHqxuni(X_s \x \A^1).$$
\xdefi

\rema
\label{rema-Phi to Gm}
The functor $\Phiqxuni_f$ actually takes values in $\SHqxuni(X_s \x \Gm)$. More precisely, the counit map $u_! u^* \Phiqxuni_f \r \Phiqxuni_f$ is an isomorphism since by \eqref{eqn-p_* Sp = 0^* Sp = i^*} we have $0^* \cofib (\cospec) = 0$. We prefer to set up the functor as above in view of the Thom--Sebastiani formula in \Cref{coro-vanishing TS add}.

If we apply $1^*$ to (i.e., forget the monodromy in) $\Phiqxuni_f$, we get $\cofib(i^* \r \psiqxuni_f j^*)$.
\xrema

(Monodromic) vanishing cycles relate to nearby cycles the same way as motives (over $\A^1$) relate to exponential motives.
More precisely, we have the following formula, where $P_{\exp}$ is defined in \eqref{eqn-P exp}.

\lemm
\label{lemm-P exp Phi}
There is an isomorphism
$$\Phiqxuni_f \simeq P_{\exp} \circ \Spqxuni.$$
\xlemm

\pf
This is a consequence of the following commutative diagram between the cofiber sequences:
$$\xymatrix{p^* i^* \ar[r]^\cospec \ar[d] & \Spqxuni_f \ar[d] \ar[r] &  \Phiqxuni_f \ar[d]^\simeq_{\text{\Cref{lem0p}}} \\ 
0 = P_{\exp} p^* i^* \ar[r]^\cospec & P_{\exp} \Spqxuni_f \ar[r]^\simeq & P_{\exp}  \Phiqxuni_f.}$$
\xpf

\section{The Thom--Sebastiani theorem}

\subsection{Setup and statement}
Throughout this section we fix two maps $f_r : X_r \r \A^1$ ($r = 1, 2$). 
We write $\Gamma_r : X_r \r X_r \x \A^1$ for their graphs and $\Gamma_{r?}$ for the associated functor on $\SHquni(-)$.
We write $Z_{r} := f_r^{-1}(0) \stackrel{i_r} \r X_r$ and $X_{r \eta} \subset X_r$ for their open complements.

Let $f := (f_1, f_2) : X := X_1 \x X_2 \r \A^2$ be the cartesian product and $f_1 + f_2, f_1 \cdot f_2 : X \r \A^1$ the sum and the product of these functions. We write $Z_{f_1 + f_2}$, $Z_{f_1 \cdot f_2}$ for their zero loci.
Let $i_\mult : Z := Z_1 \x Z_2 \r Z_{f_1 \cdot f_2}$ and similarly $i_\add$ be the inclusions of the joint zero loci.

The Thom--Sebastiani theorem relates the specialization functor for the sum and product $f_1 + f_2, f_1 \cdot f_2 : X \r \A^1$ to the ones of $f_1$ and $f_2$.
We begin by defining the relevant map.
The discussion for product and sum is nearly identical, so we mostly only spell out the latter.
Recall the multiplicative and additive convolution functors $\boxdot$ and $\boxplus$ from \Cref{prop-SHquni ring structure}.

\defi
The \emph{additive Thom--Sebastiani map} is the composite
\begin{eqnarray}
\TS_\add : \Spquni_{f_1} M_1 \boxplus \Spquni_{f_2} M_2 & := & (\id_Z \x \add)_* (i_1 \x \id_{\A^1} \x i_2 \x \id_{\A^1})^* (\Gamma_{1?} M_1 \boxtimes \Gamma_{2?} M_2) \nn \\
& \stackrel{\simeq} \gets & (i_1 \x i_2 \x \id_{\A^1})^* (\id_X \x \add)_* (\Gamma_{1?} M_1 \boxtimes \Gamma_{2?} M_2) \nonumber \\
& \stackrel{\tau} \r & (i_1 \x i_2 \x \id_{\A^1})^* \Gamma_{f_1 + f_2 ?} (M_1 \boxtimes M_2) \label{eqn-TS morphism} \\
& =: & i_\add^* \Spquni_{f_1 + f_2}(M_1 \boxtimes M_2). \label{TS-add}
\end{eqnarray}
Here the first isomorphism is the Künneth isomorphism from \Cref{prop-SHquni ring structure} (specifically see \Cref{lemm-add commutes}\eqref{item-add pullback}).
The map $\tau$ is the lax symmetric monoidal structural map of $\SH^{\quni, !}_*$, applied to
$$\xymatrix{
    (X_1, X_2) \ar[d] \ar[r]^(.4){(\Gamma_1, \Gamma_2)} & (X_1 \x \A^1, X_2 \x \A^1) \ar[d]^\boxtimes \\
    X \ar[r]^{\Gamma_1 \x \Gamma_2} & X \x \A^2 \ar[r]^{\id \x \add} & X \x \A^1
}$$
The \emph{multiplicative Thom--Sebastiani morphism} 
$$\TS_\mult : \Spquni_{f_1} M_1 \boxdot \Spquni_{f_2} M_2 \r i_\mult^* \Spquni_{f_1 \cdot f_2} (M_1 \boxtimes M_2)$$
is defined similarly replacing $\add$ by $\mult$ throughout and by using the multiplicative Künneth isomorphism, i.e., the $\boxdot$-variant of \Cref{prop-SHquni ring structure}, specifically the multiplicative variant of the isomorphism in \eqref{eqn-add box}.
\xdefi

Both $\TS_\add$ and $\TS_\mult$ are maps of functors $\SH(X_1) \t \SH(X_2) \to \SHquni(Z_1 \x Z_2 \x \A^1)$.

\theo
\label{theo-TS}
Let $S = \Spec k$ be a field of characteristic 0.
In the situation above, the additive and multiplicative Thom--Sebastiani maps are isomorphisms.
\xtheo

We prove this below. We first note the following multiplicative Thom--Sebastiani statement for (tame) nearby cycles. 

\coro
\label{coro-TS Psi}
There are isomorphisms (of functors $\SH(X_{1\eta}) \t \SH(X_{2\eta}) \r \SHquni(Z \x \Gm)$)
$$\Psiquni_{f_1} - \boxdot \Psiquni_{f_2} - \simeq i_\mult^* \Psiquni_{f_1 \cdot f_2} (- \boxtimes -).$$
Here, on the left, $\boxdot$ is the functor 
$$(\id_Z \x \mult_{\Gm})_* : \SHquni(Z_1 \x \Gm) \t \SHquni(Z_2 \x \Gm) \r  \SHquni(Z \x \Gm).$$
\xcoro

\pf
Let $j_r : X_{r\eta} \r X_r$ be the complementary inclusion of $i_r$, $r = 1, 2$. 
We have $\Psiquni_{f_r} \simeq u^* \Spquni_{f_r} j_{r*}$, see \eqref{eqn-u^* Sp j_* = Psi}.
This, the base change $u^* \mult_{\A^1 *} \simeq \mult_{\Gm *} (u \x u)^*$ and the Künneth formula for *-pushforwards \cite[Theorem~2.4.6]{JinYang:Kuenneth} give the following chain of isomorphisms 
\begin{eqnarray*}
\Psiquni_{f_1} \boxdot \Psiquni_{f_2} & = & (\id_Z \x \mult_{\Gm})_* \Psiquni_{f_1} \boxtimes \Psiquni_{f_2} \\ 
& \simeq & u^* (\id \x \mult_{\A^1})_* (\Spquni_{f_1} j_{1*} \boxtimes \Spquni_{f_2} j_{2*}) \\
& \stackrel{\text{\ref{theo-TS}}} \simeq & u^* i_\mult^* \Spquni_{f_1 f_2} (j_{1*} - \boxtimes j_{2*} -) \\
& \simeq & i_\mult^* \Psiquni_{f_1 f_2} (- \boxtimes -).
\end{eqnarray*}
\xpf

The isomorphism $\TS_\add$ can also be used to derive a formula for $i_\add^* \Psiquni_{f_1 + f_2}$. It is however slightly less convenient to state. Rather, we will now compute the vanishing cycles $\Phiquni_{f_1 + f_2}$ in terms of those of $f_1$ and $f_2$.

\coro
\label{coro-vanishing TS add}
Let $k$ be a field of characteristic 0 and $f_r : X_r \r \A^1$, $r = 1, 2$, two functions.
Then there is an isomorphism (of functors $\SH(X_1) \t \SH(X_2) \r \SHquni(Z \x \Gm)$, cf.~\Cref{rema-Phi to Gm})
$$\Phiquni_{f_1} - \boxplus \Phiquni_{f_2} - \stackrel \simeq \r i_\add^* \Phiquni_{f_1 + f_2}(- \boxtimes -).$$
\xcoro

\pf
On $\SHquni(Z \x \A^1)$ we have an isomorphism $u_! u^* P_{\exp} \simeq P_{\exp}$.
We apply this functor to the additive Thom--Sebastiani isomorphism
$$\TS_\add : \Spquni_{f_1} - \boxplus \Spquni_{f_2} - \stackrel \simeq \r i_\add^* \Spquni_{f_1 + f_2} (- \boxtimes -).$$
Our claim then follows from the compatibility of $P_{\exp}$ with pullback and additive convolution (\eqref{eq-Pexp-gf} and \eqref{eq-Pexp-boxplus}), and from \Cref{lemm-P exp Phi}.
\xpf

\subsection{Proof of \Cref{theo-TS}}
The \emph{first step} in the proof for $\TS_\mult$ is to recognize both sides as specialization systems.
Fix $(f_2, M_2)$. As functors of $(f_1 : X_1 \r \A^1, M_1 \in \SH(X_1))$, the map \eqref{eqn-TS morphism} is a morphism of specialization systems (over $\A^1 = \A^1 \gets 0$) 
$$\SH(-) \r \SHquni(- \x Z_2 \x \A^1).$$
This follows from base change; note that $\Gamma_{-?}$ preserves colimits as a right adjoint to a compact-preserving functor (\Cref{LemGeomComp}\eqref{item-SHomega}).

The \emph{second step} is the case where $X_1 = \pt \stackrel{f_1 = 0} \r \A^1$ and $M_1 = \un$. 
We identify both sides of \eqref{eqn-TS morphism} with $0_* i_2^* M_2$, where $0 : Z_2 \r Z_2 \x \A^1$.
Concerning the source of $\TS_\mult$, we have $\Spquni_0 \un \boxdot \Spquni_{f_2} M_2 \simeq \mult_* (0 \x \id_{Z_2 \x \A^1})_* \Spquni_{f_2} M_2 \simeq 0_* p_* \Spquni_{f_2} M_2 \simeq 0_* i_2^* M_2$ 
with $p : Z_2 \x \A^1 \r Z_2$. By \Cref{lem0p}, $p_* \simeq 0^*$ on $\SHquni(Z_2 \x \A^1)$, and $0^* \Spquni_{f_2} - \simeq i_2^* -$ by \eqref{eqn-p_* Sp = 0^* Sp = i^*}.
Concerning the target of $\TS_\mult$, we have $\Spquni_{0 \cdot f_2}M_2 \simeq 0_* M_2$ by \eqref{eqn-Sp i_* = 0_*}. 
One checks that $\TS_\mult(0_* \un, M_2)$ is indeed the identity map $0_* i_2^* M_2$, so an isomorphism.
By symmetry the same is true for $(M_1, \un)$.

The \emph{third step} is the observation that the claim for motives in the special case of standard generators $e_d$, $e_d^1$ is precisely the content of \Cref{exam-product of two standards} and \Cref{exam-sum of two standards} (and the similar case of the maps $\A^1 \stackrel{e_d} \r \A^1$).

\emph{Finally}, the theorem follows from \Cref{coro-reduction over A1} applied separately in both variables.

The argument for $\TS_\add$ is similar. In the second step, we use that $\Spquni_0 \un \simeq 0_* \un$ is the monoidal unit for $\boxplus$, while $0 + f_2 = f_2$.
\qed

\rema
In the case of two maps $f_r : X_r \r \A^1$ that both satisfy the assumptions of \Cref{prop-compute Sp in contracting situation}, one may prove the Thom--Sebastiani isomorphisms directly (i.e., without invoking the reduction to standard generators).
\xrema

\subsection{Coherent version}\label{Sect-coh-Thomseb}

We now upgrade the Thom--Sebastiani isomorphism to an \ii-categorically coherent statement.
Consider the category $\PSt := \Fun([1], \St)$ of \emph{pairs of stacks}, with the pointwise symmetric monoidal structure.
With the addition, $(S \stackrel 0 \r \A^1)$ is a commutative algebra object in $\PSt$.
We denote objects in the overcategory $\PSt_{\A^1}$ by $(Z \stackrel i \r X, f)$ or just $(X, Z, f)$ (i.e., $f :X \r \A^1$ and $Z \stackrel i \r X \stackrel f \r \A^1$ factors through 0). 
We denote the symmetric monoidal structure
$$(X_1, Z_1, f_1) \boxplus (X_2, Z_2, f_2) :=(X_1 \x X_2, Z_1 \x Z_2, f_1 + f_2)$$
by $\PSt_{\A^1}^\boxplus$, and write $\St_{\A^1}^\boxplus$ for the variant without $Z$. As usual, $\St^\x$ indicates the cartesian product.
We consider the lax symmetric monoidal functors, where $U$ is the forgetful functor and $\SHquni(- \x \A^1)^{*, \boxplus}$ the one from \Cref{prop6funConv}: 
$$A : (\PSt_{\A^1}^\boxplus)^\opp
\stackrel{\ev_1} \r (\St_{\A^1}^\boxplus)^\opp \stackrel U \r (\St^{\x})^\opp \stackrel {\SH^{*, \boxtimes}} \r \PrLSt,$$
$$B : (\PSt_{\A^1}^\boxplus)^\opp 
\stackrel {\ev_0} \r (\St^\x)^\opp \stackrel {\SHquni(- \x \A^1)^{*, \boxplus}} \r \PrLSt$$
given on objects by $(X, Z, f) \mapsto \SH(X)$ and $\SHquni(Z \x \x \A^1)$, respectively.
\lemm
\label{lemm-Gamma coherent}
We have a lax symmetric monoidal lax natural transformation $\Sp : A \Rightarrow B$ that is given on objects $(Z \stackrel i \r X, f)$ by the functor
$$\Spquni_{f, Z} := (i \x \id_{\A^1})^* \Gamma_{f?} : \SH(X) \r \SHquni(Z \x \A^1).$$
Applying $P_{\exp}$, we get:
$$\Phiquni_{f,Z}:=P_{\exp}\Spquni_{f, Z}:\SH(X) \r \SHquni_{\exp,\ast}(Z \x \A^1).$$
\xlemm

\pf
The key point is to show that the functors $\Gamma_f^*$ constitute an oplax symmetric monoidal natural transformation
$$\Gamma^* : \SHquni(- \x \A^1)^{*, \boxplus} \circ U \Rightarrow \SH^{*, \boxtimes} \circ U.$$
We leave an uneventful formal write-up of this to the reader, and only note that 
the binary oplax structural maps are the counit maps
\begin{eqnarray*}
\Gamma_{f_1 + f_2}^* (- \boxplus -) & = & (\Gamma_{f_1} \x \Gamma_{f_2})^* \add^* \add_* (- \boxtimes -) \\
& \r & (\Gamma_{f_1} \x \Gamma_{f_2})^* (- \boxtimes -) = \Gamma_{f_1}^* - \boxtimes \Gamma_{f_2}^* -.
\end{eqnarray*}
By \Cref{LemAdj}, the functors $\Gamma_{f?}$ form a lax symmetric monoidal lax natural transformation
$$\Gamma_? : \SH^{*, \boxtimes} \circ U \Rightarrow \SHquni(- \x \A^1)^{*, \boxplus} \circ U.$$
Its binary lax structural map $\Gamma_{f_1?} - \boxplus \Gamma_{f_2?} - \r \Gamma_{f_1 + f_2?} (- \boxtimes -)$ is the mate of the above oplax structural map. (It induces the map $\tau$ in \eqref{eqn-TS morphism}.)

The maps $i : Z \r X$ form a symmetric monoidal natural transformation $\ev_0 \Rightarrow U \circ \ev_1$ of symmetric monoidal functors $\PSt_{\A^1}^\boxplus \r \St^\x$.
Applying $\SHquni(- \x \A^1)^{*, \boxplus}$ gives a natural transformation $\SHquni(- \x \A^1)^{*, \boxplus} \circ U \circ \ev_1 \Rightarrow B$ of lax symmetric monoidal functors, given on objects by $(i \x \id_{\A^1})^*$.
We define $\Sp$ to be its composite with the restriction of $\Gamma_?$ along $\ev_1$.
\xpf

\theo (Coherent Thom--Sebastiani theorem)
\label{theo-TS coherent}
Let $S = \Spec k$ be a field of characteristic 0.
The transformation $\Sp$ from \Cref{lemm-Gamma coherent} is a (non-lax!) symmetric monoidal lax natural transformation
$$\Sp : A \Rightarrow B.$$
On objects $(X, Z, f)$ it is given by 
$$\Spquni_{f, Z} : \SH(X) \r \SHquni(Z \x \A^1).$$ 
The symmetric monoidality constraints include the isomorphisms
\begin{eqnarray*}
\Spquni_{f_1, Z_1} M_1 \boxplus \Spquni_{f_2, Z_2} M_2 & \stackrel \simeq \gets & (i_1 \x i_2 \x \id_{\A^1})^* (\Gamma_{f_1?} M_1 \boxplus \Gamma_{f_2?} M_2) \\
& \stackrel \simeq \r & (i_1 \x i_2 \x \id_{\A^1})^* \Gamma_{f_1 + f_2?} (M_1 \boxtimes M_2) \\
& = & \Spquni_{f_1 + f_2, Z_1 \x Z_2} (M_1 \boxtimes M_2).
\end{eqnarray*}
Here the first map is the Künneth isomorphism from \Cref{prop-SHquni ring structure} (which holds over any $S$), and the second one is induced by the binary lax structural map of $\Gamma_?$. The same follows for $\Phi:=P_{\exp}\Sp$.
\xtheo

\pf
By \Cref{lemm-Gamma coherent}, we need to show that the binary and unital lax structural maps of $\Sp$ are isomorphisms.
The unitality of $\Sp$, i.e., the isomorphism $0_* \un \simeq \Spquni_{0, S} \un$, is \eqref{eqn-Sp i_* = 0_*}.
Let $v_r : Z_r \r f_r^{-1}(0)$ be the map induced by $i_r$.
The binary structural map is $(v_1 \x v_2 \x \id_{\A^1})^* \TS_\add$, which is an isomorphism by \Cref{theo-TS}.
\xpf

\rema
In \Cref{lemm-Gamma coherent,theo-TS coherent}, we have suppressed the compatibility of $\Spquni$ with !-pushforwards, solely for expository simplicity. It can be included by considering not $(\PSt_{\A^1}^\boxplus)^\opp$ but rather $\Corr(\PSt_{\A^1}^\boxplus, \Cart)$ where $\Cart$ stands for cartesian squares $(X', Z') \r (X, Z)$.

The above can be repeated nearly verbatim for the \emph{multiplication} on $\A^1$: $(S \stackrel 0 \r \A^1)$ is a non-unital commutative algebra object in $\PSt$, and $\Spquni$ (resp. $\Psiquni$) is a (non-lax) non-unital symmetric monoidal lax natural transformation between the functors $\SH^{*, \boxtimes} : (\PSt_{\A^1}^\boxdot)^\opp \r \PrLSt$ (similarly as $A$ above) and $\SHquni(- \x \A^1)^{*, \boxdot}$ (similarly as $B$ above).
The binary structural map is then a pullback of $\TS_\mult$.
\xrema

\subsection{Comparison with Saito--Deligne's construction}\label{Sect-Saitodef}

In \cite{saito2026thom}, Saito, using an idea of Deligne, has constructed a Thom--Sebastiani isomorphism for mixed Hodge modules. The construction of the morphism in itself is purely motivic, using the Künneth formula for nearby cycles (proven in the motivic case in characteristic $0$ by Ayoub in \cite[Theorem 3.5.17]{Ayoub2018LesSOII}) and the monoidality of the deformation to the normal cone. We will first imitate Saito's definition in the motivic setting, show that it is the inverse of ours, and then deduce that our Thom--Sebastiani isomorphism reproduces Saito's one under the Hodge realization. Saito's proof that the Thom--Sebastiani map is an isomorphism uses conservativity of the Betti realization, and topological techniques in the latter case: those arguments do not work in our motivic setting, but the comparison with our definition shows a posteriori that it is an isomorphism also in the motivic setting.\medskip

The deformation to the normal cone is defined for any closed immersion.
In particular, given $f_r:X_r\to\A^1$, $r=1,2$, we can consider the deformation to the normal cone $D_{f_1,f_2}$ of $Z_1\x  Z_2\to X_1\x X_2$, which is given by $X_1\x X_2[R_1,R_2,T]/(R_1T-f_1,R_2T-f_2)$. The closed immersion $i_\add:Z_1 \x Z_2 \to Z_{f_1+f_2}$ induces a map $D_{f_1,f_2} \to D_{f_1+f_2}$ given by $R \mapsto R_1+R_2$.
It fits into the cartesian diagram
\[\begin{tikzcd}
X_1\x X_2\x \Gm\arrow[d,equal]\arrow[r] & D_{f_1,f_2}\arrow[d] & Z_1\x Z_2\x \A^1\x \A^1\arrow[l]\arrow[d,"i_\add\x \add"]\\
X_1\x X_2\x \Gm\arrow[d]\arrow[r] & D_{f_1+f_2}\arrow[d,"T"] & Z_{f_1+f_2}\x \A^1\arrow[l]\arrow[d]\\
\Gm\arrow[r] & \A^1 & 0.\arrow[l]
\end{tikzcd}\]
Notice that $D_{f_1,f_2}=D_{f_1}\x_{\A^1}D_{f_2}$, with the map $T_1\x_{\A^1}T_2:D_{f_1,f_2}\to\A^1$. Over a field of characteristic $0$, imitating Saito's construction from \cite{saito2026thom}, we can define:
\begin{align}\label{SaitoDef}
\Spquni_{f_1}\boxplus \Spquni_{f_2}&\simeq \add_\ast\big(\psiquni_{T_1} q^\ast(-)\boxtimes \psiquni_{T_2} q^\ast (-)\big)\nn\\
&\overset{\simeq}{\to} \add_\ast \psiquni_{T_1\x_{\A^1}T_2} q^\ast (- \boxtimes -)\nn\\
&\simeq i_\add^\ast (i_\add\x\add)_\ast \psiquni_{T_1\x_{\A^1}T_2} q^\ast (- \boxtimes -)\nn\\
&\leftarrow i_\add^\ast \psiquni_T q^\ast (- \boxtimes -)\nn\\
&\simeq i_\add^\ast\Spquni_{f_1+f_2} (- \boxtimes -)
\end{align}
where the first and the last line use Proposition \ref{PropVerdSp}. The map in the second line is the Künneth formula for (non-monodromic) nearby cycles, which is an isomorphism over a field of characteristic $0$ by \cite[Théorème 3.5.17]{Ayoub2018LesSOII}. The third line holds as $i_\add$ is a closed immersion, and the fourth line is the exchange map coming from the above diagram.  

\lemm\label{lem-compar-TS-Saito}
The morphism \eqref{SaitoDef} is the inverse of $\TS_{\add}$ (in particular, it is an isomorphism).
\xlemm

\pf
Consider the commutative diagram
\[\begin{tikzcd}
    X_1\x X_2\arrow[d,equal]\arrow[r,"\Gamma_{f_1}\x\Gamma_{f_2}"] & X_1\x X_2\x \A^1\x \A^1\arrow[d,"\id\x\add"] & Z_1\x Z_2\x \A^1\x \A^1\arrow[d,"i_\add\x\add"]\arrow[l,swap,"i_1\x i_2\x\id"]\\
    X_1\x X_2\arrow[r,"\Gamma_{f_1+f_2}"] &  X_1\x X_2\x \A^1 & Z_{f_1+f_2}\x \A^1.\arrow[l,swap,"i_{f_1+f_2}\x\id"]
\end{tikzcd}\]
The map $\TS_\add$ can be rewritten as follows:
\begin{align}
\Spquni_{f_1}\boxplus \Spquni_{f_2}&\simeq \add_\ast\big((i_1\x\id)^\ast (\Gamma_{f_1})_?\boxtimes (i_2\x\id)^\ast (\Gamma_{f_2})_?\big)\nn\\
&\to \add_\ast (i_1\x i_2\x \id)^\ast (\Gamma_{f_1}\x\Gamma_{f_2})_?(-\boxtimes-)\nn\\
&\simeq i_\add^\ast (i_\add\x\add)_\ast (i_1\x i_2\x \id)^\ast (\Gamma_{f_1}\x\Gamma_{f_2})_?(-\boxtimes-)\nn\\
&\overset{\simeq}{\leftarrow} i_\add^\ast (i_{f_1+f_2}\x\id)^\ast(\Gamma_{f_1+f_2})_?(-\boxtimes-)\nn\\
&=:i_\add^\ast \Spquni_{f_1+f_2}(-\boxtimes-)\label{SaitoDef2}
\end{align}
where the first and the last line are the definitions of $\Spquni$, the second line the Künneth morphism for $\Gamma_?$ obtained by passing to the right adjoint from the Künneth isomorphism for $\Gamma^\ast$, the third line holds as $i_\add$ is a closed immersion, and the fourth line is the exchange map coming from the above diagram, which is an isomorphism by \Cref{lemm-add commutes}\eqref{item-add pullback}. By definition of $\psiquni$, the morphism \eqref{SaitoDef} is given by similar operations in the following commutative diagram:
\[\begin{tikzcd}
    X_1\x X_2\x \Gm\arrow[d,equal]\arrow[r,"\Gamma_{D_{f_1},\eta}\x\Gamma_{D_{f_2},\eta}"] & D_{f_1}\x D_{f_2}\x \A^1\x \A^1\arrow[d,"\id\x\add"] & Z_1\x Z_2\x \A^1\x \A^1\arrow[d,"i_\add\x\add"]\arrow[l,swap,"(i_1\x 1)\x(i_2\x 1)"]\\
    X_1\x X_2\x\Gm\arrow[r,"\Gamma_{D_{f_1+f_2},\eta}"] &  D_{f_1+f_2}\x \A^1 & Z_{f_1+f_2}\x \A^1.\arrow[l,swap,"i_{f_1+f_2}\x 1"]
\end{tikzcd}\]
There is a map of commutative diagrams from this one to the one above, such that the map on the upper line is the product of the diagrams giving the morphism of Proposition~\ref{PropVerdSp} for $f_1,f_2$, and the bottom line is the diagram giving the morphism of Proposition \ref{propVerdMon} for $f_1+f_2$, hence by base change \eqref{SaitoDef} is the inverse of \eqref{SaitoDef2}.
\xpf

We make now precise the comparison with Saito's construction. From \cite[Theorem 4.4]{tubach2025nori}, for separated schemes of finite type, there are realization functors, which are natural transformations of six functor formalisms:
\begin{align}
    \rho_{\Hdg}&:\SH\to \Ind \D^b\MHM\\
    \mathrm{\rat}&: \Ind \D^b \MHM\to \Ind \D^b_c(-,\bQ)
\end{align}
where $\MHM$ is the Abelian category of mixed Hodge modules, with the six operations built by Saito (which admits a coherent version from \cite{tubach2025nori}). The composition $\mathrm{\rat}\circ \rho_{\Hdg}$ is then the Betti realization $\rho_{\Bti}$ from \cite{Ayoub:Note}. From \cite[Theorem 3.35]{tubach2025mixed}, for $f:X\to \A^1$ with $X$ a separated $\bC$-scheme of finite type, up to a shift, $\rho_{\Hdg}(\psiquni_f)\simeq \psi^S$, where the right hand term is Saito's definition of the nearby cycles for mixed Hodge modules.\medskip

In \cite[Section 4]{saito2026thom}, Saito defines a thick subcategory $\MHM(X\x\A^1)_{\mathrm{mon},!}$ of $\MHM(X\x\A^1)$. (It is often denoted by $\mathrm{MMHM}(X)$ in the Donaldson--Thomas literature, see \cite{KontsevichSoibelman:Cohomological}). By \cite[Proposition 4.3]{saito2026thom} (the extra condition (4.9) there is always satisfied in the algebraic setting, where mixed Hodge modules are always assumed to be extendable), monodromic mixed Hodge modules on $X\x\A^1$ are exactly the ones whose underlying perverse sheaf is monodromic in the sense of \cite{Verdiespecial}, \ie which are locally constant on the orbits of $\Gm$, and $\MHM(X\x\A^1)_{\mathrm{mon},!}$ is the full subcategory of monodromic mixed Hodge modules which are in $\ker(0^\ast)$. We denote by $\D^b\MHM(X\x\A^1)_{\mathrm{mon},!}$ the full subcategory of complexes in $\D^b \MHM(X \x \A^1)$ whose cohomologies lie in $\MHM(X\x\A^1)_{\mathrm{mon},!}$ (equivalently, complexes with monodromic cohomology which are in $\ker(0^\ast)$).
\medskip

Saito describes in \cite[Lemma 4.4]{saito2026thom} objects of $\MHM(X\x\A^1)_{\mathrm{mon},!}$ in terms of mixed Hodge modules $M$ on $X$ with a semisimple monodromy operator $T_s:M\to M$ and a nilpotent monodromy operator $N:M\to M(1)$. He gives an explicit formula for an exact tensor product $\overset{T}{\boxtimes}$ on the latter category, and shows in \cite[Proposition~5.1]{saito2026thom} that it agrees with the convolution product $\add_\ast(-\boxtimes-)$. He defines also a monodromic vanishing cycle $\Phi^S$ in (4.10) there.

\lemm
The realization functor $\rho_{\Hdg}:\SH(X\x\A^1)\to \Ind \D^b\MHM(X\x\A^1)$ restricts to a functor $\SHquni_{\exp,\ast}(X\x\A^1)\to \Ind \D^b\MHM(X\x\A^1)_{\mathrm{mon},!}$. Under this realization, our convolution product $\boxplus$ is sent to Saito's convolution $\overset{T}{\boxtimes}$, our monodromic vanishing cycle functor $\Phi$ is sent to Saito's monodromic vanishing cycle functor $\Phi^S$, and our Thom--Sebastiani isomorphism from Corollary \ref{coro-vanishing TS add} is sent to the inverse of Saito's isomorphism from \cite[Theorem 5.3]{saito2026thom}:
$$(i_{\add})^\ast \Phi^S_{f_1+f_2}\simeq \Phi^S_{f_1}\boxplus \Phi^S_{f_2}.$$
\xlemm

\pf
As $\rho_{\Hdg}$ commutes with the six operations, it preserves in particular the condition of being in $\ker(0^\ast)$. As the condition of being a local system and the condition of being monodromic are stable under extensions and direct factors, it suffices to show that, for generators $F$ of $\SHquni(X\x\A^1)$, $\rho_{\Hdg}(F)$ is monodromic. If $F=q_n^\ast G$, we have $(e_n)^\ast F\simeq p^\ast G'$, with $G'=(X\to X\x B\mu_n)^\ast G$. Then $(e_n)^\ast \rho_{\Bti}(F)=p^\ast \rho_{\Bti}(G')$, hence the cohomology of $\rho_{\Bti}(F)=\rat \rho_{\Hdg}(F)$ is locally constant along the orbits of $\Gm$, hence $\rho_{\Hdg}(F)$ is monodromic, which finishes the proof of the first claim.\medskip

As $\rho_{\Hdg}$ commutes with the six operations, \cite[Proposition 5.1]{saito2026thom} gives that $\rho_{\Hdg}(\boxplus)\simeq \overset{T}{\boxtimes}$.\medskip

By \Cref{rema-Phi to Gm} and \Cref{propVerdMon} we have isomorphisms
$$\Phiquni_f\simeq u_!u^\ast \Phiquni_f := u_!\cofib(i^\ast q^\ast \to \Psiquni_f j^*)\simeq u_!\cofib(i^\ast\to \psiquni_{f/r} j^*)q^\ast.$$
Applying $\rho_\Hdg$ we get 
$$\rho_{\Hdg}(\Phiquni_f)\simeq \rho_{\Hdg}(u_!\cofib(i^\ast\to \psiquni_{f/r})q^\ast)\simeq u_!\cofib(i^\ast\to \psi^S_{f/r})q^\ast=: u_!\phi^S_{f/r}q^\ast=:\Phi^S_f$$
where the second isomorphism is \cite[Theorem 3.35]{tubach2025mixed} and the last two are Saito's definition.\medskip

Denote by $\Sp^S$ Saito's definition of the Verdier specialization (see before Proposition~3.3 there). Using Proposition \ref{propVerdMon} and \cite[Theorem 3.35]{tubach2025mixed}, we have $\rho_{\Hdg}(\Spquni)\simeq \Sp^S$. In \cite[Theorem 3.6]{saito2026thom}, Saito uses exactly the same definition as in \eqref{SaitoDef}, but at the level of mixed Hodge modules, to define an isomorphism $\TS_{\add}^S$. 
Hence, using the naturality of the Hodge realization and Lemma \ref{lem-compar-TS-Saito}, we have $\rho_{\Hdg}(\TS_{\add})\simeq (\TS_{\add}^S)^{-1}$. Saito deduces his Thom--Sebastiani isomorphism from $\TS_{\add}^S$ exactly as we do, by writing $\Phi^S\simeq P_{\exp}\Sp^S$, hence the result follows.
\xpf 

\rema
Schürmann's comparison result from \cite[Proposition A.2]{brav2012symmetries} states that, under the forgetful functor $\rat 1^\ast[-1]:\D^b\MHM(-\x\A^1)\to \D^b_c(-,\bQ)$, Saito's Thom--Sebastiani isomorphism is sent to Massey's Thom--Sebastiani isomorphism from \cite{massey2001sebastiani}. Therefore, $\rho_{\Bti}1^\ast[-1]:\SHquni(-\x\A^1)\to\Ind \D^b_c(-,\bQ)$ sends our Thom--Sebastiani isomorphism from Corollary \ref{coro-vanishing TS add} to Massey's isomorphism from \cite{massey2001sebastiani}, which in turn is the same as the original one by Sebastiani and Thom.
\xrema

\bibliography{main}
\bibliographystyle{alphaurl}

\end{document}